\documentclass[12pt]{article}

\usepackage{amsmath,amssymb,amsthm,amscd,a4wide,upref}

\usepackage[enableskew]{youngtab}
\usepackage{ytableau}

\usepackage{hyperref}
\hypersetup{colorlinks,citecolor=blue,filecolor=black,linkcolor=blue,urlcolor=blue}

\usepackage{lmodern}     
\usepackage[T1]{fontenc}

\begin{document}


\newcommand{\non}{\nonumber}
\newcommand{\scl}{\scriptstyle}
\newcommand{\sclnearrow}{{\scl\nearrow}\ts}
\newcommand{\scloplus}{{\scl\bigoplus}}
\newcommand{\wt}{\widetilde}
\newcommand{\wh}{\widehat}
\newcommand{\ot}{\otimes}
\newcommand{\fand}{\quad\text{and}\quad}
\newcommand{\Fand}{\qquad\text{and}\qquad}
\newcommand{\ts}{\,}
\newcommand{\tss}{\hspace{1pt}}
\newcommand{\lan}{\langle\ts}
\newcommand{\ran}{\ts\rangle}
\newcommand{\vl}{\tss|\tss}
\newcommand{\qin}{q^{-1}}
\newcommand{\tpr}{t^{\tss\prime}}
\newcommand{\spr}{s^{\tss\prime}}
\newcommand{\di}{\partial}
\newcommand{\hra}{\hookrightarrow}
\newcommand{\antiddots}
    {\underset{\displaystyle\cdot\quad\ }
    {\overset{\displaystyle\quad\ \cdot}{\cdot}}}
\newcommand{\dddots}
    {\underset{\displaystyle\quad\ \cdot}
    {\overset{\displaystyle\cdot\quad\ }{\cdot}}}
\newcommand{\atopn}[2]{\genfrac{}{}{0pt}{}{#1}{#2}}

\renewcommand{\le}{\leqslant}
\renewcommand{\leq}{\leqslant}
\renewcommand{\ge}{\geqslant}
\renewcommand{\geq}{\geqslant}

\newcommand{\su}{s^{}}
\newcommand{\vac}{\mathbf{1}}
\newcommand{\vacf}{\tss|0\rangle}
\newcommand{\BL}{ {\overline L}}
\newcommand{\BE}{ {\overline E}}
\newcommand{\BP}{ {\overline P}}
\newcommand{\BT}{ {\overline T}}
\newcommand{\oPhi}{ {\overline \Phi}}
\newcommand{\oY}{ {\overline Y}}
\newcommand{\ovp}{ {\overline \vp}}
\newcommand{\opsi}{ {\overline \psi}}
\newcommand{\ol}{\overline}
\newcommand{\pr}{^{\tss\prime}}
\newcommand{\ba}{\bar{a}}
\newcommand{\bb}{\bar{b}}
\newcommand{\eb}{\bar{e}}
\newcommand{\bi}{\bar{\imath}}
\newcommand{\bj}{\bar{\jmath}}
\newcommand{\bk}{\bar{k}}
\newcommand{\bl}{\bar{l}}
\newcommand{\hb}{\mathbf{h}}
\newcommand{\gb}{\mathbf{g}}
\newcommand{\For}{\qquad\text{or}\qquad}
\newcommand{\OR}{\qquad\text{or}\qquad}
\newcommand{\emp}{\mbox{}}


\newcommand{\U}{{\rm U}}
\newcommand{\Z}{{\rm Z}}
\newcommand{\ZY}{{\rm ZY}}
\newcommand{\Ar}{{\rm A}}
\newcommand{\Br}{{\rm B}}
\newcommand{\Cr}{{\rm C}}
\newcommand{\Fr}{{\rm F}}
\newcommand{\Mr}{{\rm M}}
\newcommand{\Sr}{{\rm S}}
\newcommand{\Prm}{{\rm P}}
\newcommand{\Lr}{{\rm L}}
\newcommand{\Ir}{{\rm I}}
\newcommand{\Jr}{{\rm J}}
\newcommand{\Qr}{{\rm Q}}
\newcommand{\Rr}{{\rm R}}
\newcommand{\X}{{\rm X}}
\newcommand{\Y}{{\rm Y}}
\newcommand{\DY}{ {\rm DY}}
\newcommand{\Or}{{\rm O}}
\newcommand{\SO}{{\rm SO}}
\newcommand{\GL}{{\rm GL}}
\newcommand{\cri}{{\rm cri}}
\newcommand{\Spr}{{\rm Sp}}
\newcommand{\Zr}{{\rm Z}}
\newcommand{\ev}{{\rm ev}}
\newcommand{\Pf}{{\rm Pf}}
\newcommand{\Ann}{{\rm{Ann}\ts}}
\newcommand{\Norm}{{\rm Norm\tss}}
\newcommand{\Ad}{{\rm Ad}}
\newcommand{\SY}{{\rm SY}}
\newcommand{\Pff}{{\rm Pf}\tss}
\newcommand{\Hf}{{\rm Hf}\tss}
\newcommand{\trts}{{\rm tr}\ts}
\newcommand{\otr}{{\rm otr}}
\newcommand{\row}{{\rm row}}
\newcommand{\End}{{\rm{End}\ts}}
\newcommand{\Mat}{{\rm{Mat}}}
\newcommand{\Hom}{{\rm{Hom}}}
\newcommand{\id}{{\rm id}}
\newcommand{\middd}{{\rm mid}}
\newcommand{\ch}{{\rm{ch}\ts}}
\newcommand{\ind}{{\rm{ind}\ts}}
\newcommand{\Normts}{{\rm{Norm}\ts}}
\newcommand{\mult}{{\rm{mult}}}
\newcommand{\per}{{\rm per}\ts}
\newcommand{\sgn}{{\rm sgn}\ts}
\newcommand{\sign}{{\rm sign}\ts}
\newcommand{\qdet}{{\rm qdet}\ts}
\newcommand{\sdet}{{\rm sdet}\ts}
\newcommand{\Ber}{{\rm Ber}\ts}
\newcommand{\inv}{{\rm inv}\ts}
\newcommand{\inva}{{\rm inv}}
\newcommand{\grts}{{\rm gr}\ts}
\newcommand{\grpr}{{\rm gr}^{\tss\prime}\ts}
\newcommand{\degpr}{{\rm deg}^{\tss\prime}\tss}
\newcommand{\Cond}{ {\rm Cond}\tss}
\newcommand{\Symm}{{\rm{sym}}}
\newcommand{\Fun}{{\rm{Fun}\ts}}
\newcommand{\Rep}{{\rm{Rep}\ts}}
\newcommand{\sh}{{\rm{sh}}}
\newcommand{\weight}{{\rm{wt}\ts}}
\newcommand{\chara}{{\rm{char}\ts}}
\newcommand{\diag}{ {\rm diag}}
\newcommand{\Bos}{ {\rm Bos}}
\newcommand{\Ferm}{ {\rm Ferm}}
\newcommand{\cdet}{ {\rm cdet}}
\newcommand{\rdet}{ {\rm rdet}}
\newcommand{\imm}{ {\rm imm}}
\newcommand{\ad}{ {\rm ad}}
\newcommand{\tr}{ {\rm tr}}
\newcommand{\gr}{ {\rm gr}\tss}
\newcommand{\str}{ {\rm str}}
\newcommand{\loc}{{\rm loc}}
\newcommand{\Gr}{{\rm G}}
\newcommand{\st}{\mathrm{st}}
\newcommand{\oL}{{\ol L}}

\newcommand{\twobar}{{\bar 2}}
\newcommand{\threebar}{{\bar 3}}


\newcommand{\AAb}{\mathbb{A}\tss}
\newcommand{\CC}{\mathbb{C}}
\newcommand{\KK}{\mathbb{K}\tss}
\newcommand{\QQ}{\mathbb{Q}\tss}
\newcommand{\SSb}{\mathbb{S}\tss}
\newcommand{\TT}{\mathbb{T}\tss}
\newcommand{\ZZ}{\mathbb{Z}\tss}
\newcommand{\Sbb}{\mathbb{S}}
\newcommand{\ZZb}{\mathbb{Z}}


\newcommand{\Ac}{{\mathcal A}}
\newcommand{\Bc}{{\mathcal B}}
\newcommand{\Cc}{{\mathcal C}}
\newcommand{\Cl}{{\mathcal Cl}}
\newcommand{\Dc}{{\mathcal D}}
\newcommand{\Ec}{{\mathcal E}}
\newcommand{\Fc}{{\mathcal F}}
\newcommand{\Jc}{{\mathcal J}}
\newcommand{\Gc}{{\mathcal G}}
\newcommand{\Hc}{{\mathcal H}}
\newcommand{\Lc}{{\mathcal L}}
\newcommand{\Nc}{{\mathcal N}}
\newcommand{\Xc}{{\mathcal X}}
\newcommand{\Yc}{{\mathcal Y}}
\newcommand{\Oc}{{\mathcal O}}
\newcommand{\Pc}{{\mathcal P}}
\newcommand{\Qc}{{\mathcal Q}}
\newcommand{\Rc}{{\mathcal R}}
\newcommand{\Sc}{{\mathcal S}}
\newcommand{\Tc}{{\mathcal T}}
\newcommand{\Uc}{{\mathcal U}}
\newcommand{\Vc}{{\mathcal V}}
\newcommand{\Wc}{{\mathcal W}}
\newcommand{\Zc}{{\mathcal Z}}
\newcommand{\HC}{{\mathcal {HC}}}


\newcommand{\asf}{\mathsf a}
\newcommand{\bsf}{\mathsf b}
\newcommand{\csf}{\mathsf c}
\newcommand{\nsf}{\mathsf n}


\newcommand{\Sym}{\mathfrak S}
\newcommand{\h}{\mathfrak h}
\newcommand{\q}{\mathfrak q}
\newcommand{\n}{\mathfrak n}
\newcommand{\m}{\mathfrak m}
\newcommand{\p}{\mathfrak p}
\newcommand{\gl}{\mathfrak{gl}}
\newcommand{\oa}{\mathfrak{o}}
\newcommand{\spa}{\mathfrak{sp}}
\newcommand{\osp}{\mathfrak{osp}}
\newcommand{\g}{\mathfrak{g}}
\newcommand{\kgot}{\mathfrak{k}}
\newcommand{\agot}{\mathfrak{a}}
\newcommand{\bgot}{\mathfrak{b}}
\newcommand{\sll}{\mathfrak{sl}}
\newcommand{\f}{\mathfrak{f}}
\newcommand{\z}{\mathfrak{z}}
\newcommand{\Zgot}{\mathfrak{Z}}


\newcommand{\al}{\alpha}
\newcommand{\be}{\beta}
\newcommand{\ga}{\gamma}
\newcommand{\de}{\delta}
\newcommand{\De}{\Delta}
\newcommand{\Ga}{\Gamma}
\newcommand{\ep}{\ve}
\newcommand{\ee}{\epsilon^{}}
\newcommand{\ve}{\varepsilon}
\newcommand{\ls}{\ts\lambda\ts}
\newcommand{\vk}{\varkappa}
\newcommand{\vs}{\varsigma}
\newcommand{\vt}{\vartheta}
\newcommand{\ka}{\kappa}
\newcommand{\vp}{\varphi}
\newcommand{\la}{\lambda}
\newcommand{\La}{\Lambda}
\newcommand{\si}{\sigma}
\newcommand{\ta}{\theta}
\newcommand{\ze}{\zeta}
\newcommand{\om}{\omega}
\newcommand{\Om}{\Omega}
\newcommand{\up}{\upsilon}


\newtheorem{thm}{Theorem}[section]
\newtheorem{lemma}[thm]{Lemma}
\newtheorem{prop}[thm]{Proposition}
\newtheorem{cor}[thm]{Corollary}
\newtheorem{conj}[thm]{Conjecture}

\theoremstyle{definition}
\newtheorem{definition}[thm]{Definition}
\newtheorem{example}[thm]{Example}

\theoremstyle{remark}
\newtheorem{remark}[thm]{Remark}

\newcommand{\bth}{\begin{thm}}
\renewcommand{\eth}{\end{thm}}
\newcommand{\bpr}{\begin{prop}}
\newcommand{\epr}{\end{prop}}
\newcommand{\ble}{\begin{lemma}}
\newcommand{\ele}{\end{lemma}}
\newcommand{\bco}{\begin{cor}}
\newcommand{\eco}{\end{cor}}
\newcommand{\bex}{\begin{example}}
\newcommand{\eex}{\end{example}}
\newcommand{\bde}{\begin{definition}}
\newcommand{\ede}{\end{definition}}
\newcommand{\bre}{\begin{remark}}
\newcommand{\ere}{\end{remark}}
\newcommand{\bcj}{\begin{conj}}
\newcommand{\ecj}{\end{conj}}

\renewcommand{\theequation}{\arabic{section}.\arabic{equation}}

\numberwithin{equation}{section}


\newcommand{\bpf}{\begin{proof}}
\newcommand{\epf}{\end{proof}}


\def\beql#1{\begin{equation}\label{#1}}

\newcommand{\bal}{\begin{aligned}}
\newcommand{\eal}{\end{aligned}}
\newcommand{\beq}{\begin{equation}}
\newcommand{\eeq}{\end{equation}}
\newcommand{\ben}{\begin{equation*}}
\newcommand{\een}{\end{equation*}}

\title{\Large\bf Quantum queer Berezinian and Gelfand invariants}

\author{Ming Liu,\quad Alexander Molev\quad
and\quad Jian Zhang}

\date{} 
\maketitle


\begin{abstract}
We continue our investigation of the quantum queer superalgebra $\U_q(\q_n)$
and its affine counterpart $\U_q(\wh\q_n)$. We prove the conjecture stated in our
previous work which connects the families of
central elements in
these algebras via the
evaluation homomorphism. We calculate the eigenvalues of the Gelfand invariants
in $\U_q(\q_n)$ acting in highest weight representations by producing quantum
analogues of the Perelomov--Popov formulas. We also give an explicit expression
for the queer version of the quantum Berezinian which encodes a family of central
elements of $\U_q(\wh\q_n)$ and derive the associated quantum Liouville formula.
We use a similar approach to derive a quantum Berezinian
formula for the Yangian $\Y(\q_n)$ thus modifying and
extending Nazarov's construction for $n=1$.



\end{abstract}

\section{Introduction}
\label{sec:int}

In a pioneering work of Nazarov~\cite{n:qby}, the {\em quantum Berezinian} was
produced to construct a family of central elements of the {\em Yangian} $\Y(\gl_{m|n})$
associated with the general linear Lie superalgebra $\gl_{m|n}$, and a {\em quantum Liouville formula}
connecting different families of central elements was proved;
see also \cite{n:yg}. The properties of the quantum Berezinian
were further investigated in \cite{g:gd} and these results
were generalized to arbitrary parity sequences in \cite{t:sa}.
A $q$-analogue of the quantum Berezinian
for the quantum affine superalgebra
associated with $\gl_{m|n}$ was constructed in
\cite{jlz:qb}, where its centrality property was also established along with
the corresponding quantum Liouville formula.
A quantum Berezinian for the class of {\em super Manin matrices} was introduced in \cite{mr:mm},
where its connections with the super Sugawara operators were established.

It is natural to expect that analogous constructions should be available for
the {\em queer} (or {\em strange}) {\em Lie superalgebra} $\q_n$ which is another
remarkable super-version of the
general linear Lie algebra. The {\em Yangian} $\Y(\q_n)$ was introduced in \cite{n:yq},
where a family of its central elements was produced, whereas
a quantum Berezinian for $\Y(\q_1)$ was constructed in \cite{n:qb}.
A Drinfeld presentation for the Yangian $\Y(\q_n)$ was given in \cite{cw:dp},
and the central elements were expressed in terms of the new presentation.
A different family of central elements in $\Y(\q_1)$ was produced in \cite{ps:rp},
and its connection with the quantum Berezinian was pointed out in \cite{ch:nc};
see also Remark~\ref{rem:compare} below.

Our goal in this paper is to further investigate the centers of the
{\em quantum queer loop superalgebra} $\U_q(\wh\q_n)$ and the Yangian $\Y(\q_n)$.
We will mainly work with the superalgebra $\U_q(\wh\q_n)$, as introduced by Chen and Guay~\cite{cg:ta},
and apply similar arguments to deduce the corresponding results for the Yangian.
In our previous work \cite{lmz:ce}, we connected the quantum queer loop superalgebra
with the Olshanski quantum queer superalgebra $\U_q(\q_n)$ \cite{o:qu} via
the evaluation epimorphism
\beql{ev}
\ev:\U_q(\wh\q_n)\to\U_q(\q_n).
\eeq
We conjectured that the central elements in both algebras produced in \cite{lmz:ce}
are related by this epimorphism. The central elements in $\U_q(\q_n)$
are queer analogous of the well-known Gelfand invariants for classical Lie algebras,
and they turned out to coincide with the central elements found earlier by Savage~\cite{s:qi}.
Here we prove the conjecture and calculate the Harish-Chandra images
of the queer Gelfand invariants by calculating their eigenvalues in
highest weight modules over $\U_q(\q_n)$ via Perelomov--Popov-type formulas;
see Theorems~\ref{thm:generating}
and \ref{thm:main} below. In the classical limit $q\to 1$, we recover the eigenvalue formulas
previously appeared in \cite{bk:mr} and \cite{gn:ap}; see Remark~\ref{rem:classical-comparison}.

Furthermore, we prove in Theorem~\ref{thm:liouville} that there exists a queer version
of the {\em quantum Berezinian} $b(v)$ which is a formal series with coefficients in
the center of $\U_q(\wh\q_n)$,
by requiring that it satisfies
the corresponding queer {\em quantum Liouville formula} \eqref{eq:liouville},
analogous to the Yangian formula of Nazarov~\cite{n:qby}
and its $q$-version of Belliard and Ragoucy~\cite{br:nb} whose
detailed proof was given in \cite{jlm:eq}.
Then we extend the Yangian Gauss decomposition of Chang and Wang~\cite{cw:dp} to the
quantum queer loop superalgebra to
deduce an explicit
formula for the quantum Berezinian $b(v)$; see Theorem~\ref{thm:explicit-berezinian}.

We discuss the Yangian counterparts of the above results in Section~\ref{sec:yang},
where we give an explicit formula for the quantum Berezinian; see Theorem~\ref{thm:yangian-branch}.
This answers the question raised in \cite{n:qb} concerning the
construction of the quantum Berezinian for the Yangian $\Y(\q_n)$.
Note, however, that for $n=1$ our formula is different from the one in
\cite{n:qb}, although both expressions have the same classical limit which coincides
with the corresponding commutative Berezinian; see Remark~\ref{rem:yangian-berezinian-symbol}.

\section{The evaluated central series and Gelfand invariants}
\label{sec:se}

Fix a nonzero complex number $q$ which is not a root of unity. Set $\ve=q-q^{-1}$ and
\ben
I_n=\{-n,\ldots,-1,1,\ldots,n\},\qquad
\bi=\begin{cases}1&\text{for}\quad i<0,\\0&\text{for}\quad i>0.\end{cases}
\een
Consider the $\ZZ_2$-graded vector space $\CC^{n|n}$ over the field of complex numbers with the
canonical basis
$e_{-n},\dots,e_{-1},e_1,\dots,e_n$, where
the vector $e_i$ has the parity
$\bi\mod 2$.

The endomorphism algebra $\End\CC^{n|n}$ is then equipped with a $\ZZ_2$-gradation with
the parity of the matrix unit $E_{ij}$ found by
$\bi+\bj\mod 2$. We will identify
the algebra of
even matrices over a superalgebra $\Ac$ with the tensor product algebra
$\Ac\ot\End\CC^{n|n}$, so that a square matrix $A=(A_{ij})$ of size $2n$
is regarded as the element
\beql{signsma}
A=\sum_{i,j=-n}^{n}A_{ij}\ot E_{ij}(-1)^{\bi\tss\bj+\bj}\in\Ac\ot\End\CC^{n|n},
\eeq
where the entries $A_{ij}$ are assumed to be homogeneous of parity $\bi+\bj\mod 2$.
The extra signs are necessary to keep the usual rule for the matrix multiplication
without signs.
The zero value will be skipped in similar summation formulas.

The {\em super-transposition} is defined on the matrix units
by $(E_{ij})^{\st}=(-1)^{\bi\bj+\bj}E_{ji}$.
Then for an even matrix $A=(A_{ij})$ we have
\begin{equation}\label{eq:transpose}
	(A^{\st})_{ij}=(-1)^{\bi\bj+\bj}A_{ji},
	\qquad ((A^{\st})^{\st})_{ij}=(-1)^{\bi+\bj}A_{ij}.
\end{equation}
In particular, for a matrix with rows and columns labelled by
$(-i,i)$ with $i>0$, we have
\beql{stratwo}
\begin{pmatrix}a&b\\c&d\end{pmatrix}^{\st}
=\begin{pmatrix}a&c\\-b&d\end{pmatrix}.
\eeq
The {\em supertrace} of an even matrix $A$ is defined by
\begin{equation}\label{eq:supertrace}
	\str A=\sum_{i\in I_n}(-1)^{\bi}A_{ii}.
\end{equation}

The {\em Olshanski $R$-matrix} is the element $S\in \End\CC^{n|n}\ot\End\CC^{n|n}$
defined by
\beql{S}
S=\sum_{i,j=-n}^n q^{(\de_{i,j}+\de_{-i,j})(1-2\bj)}_{}E_{ii}\ot E_{jj}
+\ve \sum_{i>j}(-1)^{\bj}(E_{ij}+E_{-i,-j})\ot E_{ji}.
\eeq
Following \cite{o:qu},
define the {\em quantum queer superalgebra} $\U_q(\q_n)$
as a $\ZZ_2$-graded algebra generated by the entries $L_{ij}$
of the upper-triangular matrix $L=(L_{ij})$.
The parity of the generator
$L_{ij}$ is $\bi+\bj$, where $i\leqslant j$ with $i$ and $j$
running over the set $I_n$.
The generators
satisfy the following defining relations.
Consider the elements of the tensor product superalgebra
\ben
\U_q(\q_n)\ot\End\CC^{n|n}\ot\End\CC^{n|n}
\een
given by
\ben
L_1=\sum_{i\leqslant j} L_{ij}\ot E_{ij}\ot 1\fand
L_2=\sum_{i\leqslant j} L_{ij}\ot 1\ot E_{ij},
\een
with no signs occurring in accordance with \eqref{signsma}.
The defining relations for the superalgebra $\U_q(\q_n)$ take
the form of the relation
\beql{RTT}
L_1 L_2\tss S=S\tss L_2 L_1,
\eeq
where $S$ is identified with the element $1\ot S$, together with
the relations
\ben
L_{ii}L_{-i,-i}=L_{-i,-i}L_{ii}=1,\qquad i=1,\dots,n.
\een
We set $K_i = L_{ii}$ for $i=1,\dots,n$ and so
$L_{-i,-i} = K_i^{-1}$.

Now consider the {\em Jones--Nazarov $R$-matrix}
\beql{jns}
S(u,v)=S+\frac{\ep\tss P}{u^{-1}v-1}+\frac{\ep\tss PJ_1J_2}{u\tss v-1},
\eeq
where the permutation operator $P$ is given by
\ben
P=\sum_{i,j=-n}^n E_{ij}\ot E_{ji}(-1)^{\bj}\in \End\CC^{n|n}\ot\End\CC^{n|n},
\een
while $J_1=J\ot 1$ and $J_2=1\ot J$ for the odd element $J$ given by
\ben
J=\sum_{i=-n}^n E_{i,-i}(-1)^{\bi}\in \End\CC^{n|n}.
\een
According to
\cite{jn:as}, the function $S(u,v)$
satisfies the parameter-dependent Yang--Baxter equation.

Following Chen and Guay~\cite{cg:ta},
define the {\em quantum queer loop superalgebra} $\U_q(\wh\q_n)$
as a $\ZZ_2$-graded algebra with generators
$L^{(r)}_{ij}$ of parity $\bi+\bj$, where $i$ and $j$
run over the set of indices $I_n$ and $r=0,1,\dots$.
The generators
satisfy the following defining relations.
Introduce the formal series
\beql{tiju}
L_{ij}(u)=\sum_{r=0}^{\infty}L_{ij}^{(r)}\ts u^{-r}
\in \U_q(\wh\q_n)[[u^{-1}]]
\eeq
and combine them into the matrix $L(u)=(L_{ij}(u))$.
Consider the elements of the tensor product superalgebra
\beql{tenpraff}
\U_q(\wh\q_n)\ot\End\CC^{n|n}\ot\End\CC^{n|n}
\eeq
given by
\ben
L_1(u)=\sum_{i,j=-n}^{n} L_{ij}(u)\ot E_{ij}\ot 1(-1)^{\bi\tss\bj+\bj}\fand
L_2(u)=\sum_{i,j=-n}^{n} L_{ij}(u)\ot 1\ot E_{ij}(-1)^{\bi\tss\bj+\bj}.
\een
The defining relations for the superalgebra $\U_q(\wh\q_n)$ have
the form of the RLL relation
\beql{RTTuv}
L_1(u)\tss L_2(v)\tss S(u,v)=S(u,v)\tss L_2(v)\tss L_1(u),
\eeq
together with the conditions on matrix $L^{(0)}=(L^{(0)}_{ij})$:
\ben
L^{(0)}_{ii}L^{(0)}_{-i,-i}=L^{(0)}_{-i,-i}L^{(0)}_{ii}=1,\qquad i=1,\dots,n,
\een
and
$L^{(0)}_{ij}=0$ for $i>j$. The superalgebra $\U_q(\q_n)$ can be regarded
as a subalgebra of $\U_q(\wh\q_n)$ via the embedding $L\to L^{(0)}$.

Introduce the even matrix $\oL=(\oL_{ij})$ by
\beql{lbar}
\oL=JLJ=-\sum_{i\leqslant j} L_{ij}\ot E_{-i,-j}=-\sum_{i\geqslant j} L_{-i,-j}\ot E_{ij}
\eeq
so that
its entries are found by
\begin{equation}\label{eq:bar-entries}
	\oL_{ij}=-(-1)^{\bi\tss\bj+\bj}L_{-i,-j}.
\end{equation}
In particular, $L$ is lower triangular, and for $i>0$ we have
\ben
\overline{L}_{ii} = -K_i^{-1}, \qquad\overline{L}_{-i,-i} = -K_i, \qquad\overline{L}_{i,-i} = L_{-i,i}.
\een
By \cite[Theorem~2.1]{lmz:ce},
the mapping
\beql{evexp}
\ev:L(u)\mapsto L+\oL\tss u^{-1}
\eeq
defines a homomorphism $\U_q(\wh\q_n)\to \U_q(\q_n)$, identical on the subalgebra $\U_q(\q_n)$.
By another principal result of \cite{lmz:ce},
there exists an even central series $z(u)$ in $u^{-1}$ satisfying
\begin{equation}\label{eq:central}
	L(u)^{\st}D\big(L(u)^{-1}\big)^{\st}=z(u)D,
\end{equation}
where
\ben
D=\sum\limits_{i=-n}^n q^{-2\tss|i|}\tss E_{ii}\in \End\CC^{n|n}.
\een
We will use the abbreviations
\beql{ab}
A(u)=L+\oL\tss u^{-1},\qquad B(u)=A(u)^{-1}
\eeq
and set $Z_n(u)=\ev(z(u))$. Then the application of $\ev$ to \eqref{eq:central} gives
\begin{equation}\label{eq:evcentral}
	A(u)^{\st}D B(u)^{\st}=Z_n(u)D.
\end{equation}
Moreover, it was shown in \cite[Theorem~4.1]{lmz:ce} that the elements
\beql{qgi}
C_m =\str\ts D\big(L\oL^{-1}\big)^m,
\eeq
which can be called
the {\em queer Gelfand invariants}, are central in
$\U_q(\q_n)$; see also \cite[Eq.~(8.7)]{s:qi} for a different derivation.

In the following theorem, we give the relation between
$Z_n(u)$ and the Gelfand invariants $C_m$, whose existence was conjectured in
\cite{lmz:ce}, as illustrated by Example~5.4 therein for $n=1$ (although
the sign in the final formula is to be corrected as follows from the theorem).

\bth\label{thm:generating}
We have the identity of formal series in $u^{-1}$ whose coefficients are
central elements in $\U_q(\q_n)${\rm :}
\beql{eq:generating}
		Z_n(u)=1+(q^2-1)\ts q^{2n}\sum_{m=1}^{\infty}(-1)^mu^{-m} C_m.
\eeq
\eth

\bpf
We start with a lemma.

\ble\label{lem:mixed}
The matrices $L$ and $B(u)$ satisfy the relation
\begin{equation}\label{eq:mixed}
	L_2SB_1(u)=B_1(u)SL_2.
\end{equation}
Hence, if
$i>0$ and $k\leqslant i$ then
\beql{eq:component}
		qL_{ki}B_{ik}(u)+\ve\sum_{k\leqslant l<i}L_{kl}B_{lk}(u)
		=(-1)^{\bk}q^{1-2\bk}B_{ik}(u)L_{ki}
		+\ve\sum_{k<l\leqslant i}B_{il}(u)L_{li}.
\eeq
In particular, $K_iB_{ii}(u)=B_{ii}(u)K_i$.
\ele

\bpf
By \cite[Lemma~2.2]{lmz:ce},
\ben
	\oL_1L_2S
	=SL_2\oL_1.
\een
	Together with \eqref{RTT}, this gives $A_1(u)L_2S=SL_2A_1(u)$.
	Multiplication by $B_1(u)$ from the left and from the right proves
	\eqref{eq:mixed}.	
	Comparing the coefficients of $E_{ik}\otimes E_{ki}$ on both sides of \eqref{eq:mixed}
for $i>0$ and $k\leqslant i$
	 gives \eqref{eq:component}.
\epf

Return to the proof of the theorem and take
the $(n,n)$-entry in \eqref{eq:evcentral} with the use of
	\eqref{eq:transpose} to get
	\begin{equation}\label{eq:Z-entry}
		Z_n(u)=q^{2n}\sum_{j\in I_n}(-1)^{\bj}q^{-2|j|}A_{jn}(u)B_{nj}(u).
	\end{equation}
	Since $\oL$ is lower triangular and $\oL_{nn}=-K_n^{-1}$,
	\begin{equation}\label{eq:Z-L-entry}
		Z_n(u)=q^{2n}\sum_{j\in I_n}(-1)^{\bj}q^{-2|j|}L_{jn}B_{nj}(u)
		-u^{-1}K_n^{-1}B_{nn}(u).
	\end{equation}
	Set $i=n$, $k=j$ in \eqref{eq:component}. Then its left hand side can be written as
	$q^{-1}L_{jn}B_{nj}(u)+\ve(LB(u))_{jj}$. Equivalently, we have
	\begin{equation}\label{eq:commute}
		\begin{split}
			L_{jn}B_{nj}(u)={}&(-1)^{\bj}q^{2-2\bj}B_{nj}(u)L_{jn}\\[0.4em]
			&+(q^2-1)\sum_{k>j}B_{nk}(u)L_{kn}-(q^2-1)(LB(u))_{jj}.
		\end{split}
	\end{equation}
	By multiplying this identity by $(-1)^{\bj}q^{-2|j|}$ and summing over $j$, we get
	\ben
	\begin{aligned}
		\sum_j(-1)^{\bj}q^{-2|j|}L_{jn}B_{nj}(u)
		&=
		\sum_j q^{2-2\bj-2|j|}B_{nj}(u)L_{jn}
		+(q^2-1)\sum_j\sum_{k>j}
		(-1)^{\bj}q^{-2|j|}B_{nk}(u)L_{kn}\\
		&-(q^2-1)\sum_j(-1)^{\bj}q^{-2|j|}(LB(u))_{jj}
\end{aligned}
	\een
which equals
\ben
	\sum_k
			\Big[
			q^{2-2\bk-2|k|}
			+(q^2-1)\sum_{j<k}(-1)^{\bj}q^{-2|j|}
			\Big]B_{nk}(u)L_{kn}
		-(q^2-1)\sum_j(-1)^{\bj}q^{-2|j|}(LB(u))_{jj}.
	\een
For the coefficient of $B_{nk}(u)L_{kn}$, we have
	\begin{equation}\label{eq:geometric}
		q^{2-2\bar{k}-2|k|}
		+(q^2-1)\sum_{j<k}(-1)^{\bj}q^{-2|j|}=q^{-2n}.
	\end{equation}
Hence,
	\begin{equation}\label{eq:weighted}
		\sum_j(-1)^{\bj}q^{-2|j|}L_{jn}B_{nj}(u)
		=q^{-2n}(B(u)L)_{nn}-(q^2-1)\str\ts DLB(u).
	\end{equation}
	The lower triangularity of $\oL$ implies
	\begin{align*}
	(B(u)L)_{nn}=1+u^{-1}B_{nn}(u)K_n^{-1}.
	\end{align*}
	By Lemma~\ref{lem:mixed}, $B_{nn}(u)$ commutes with $K_n$.
	Substitution into \eqref{eq:Z-L-entry} therefore gives
	\begin{equation}\label{eq:Z-LB}
		Z_n(u)=1-(q^2-1)\ts q^{2n}\str(DLB(u)).
	\end{equation}
On the other hand,	
	the factorization $A(u)=(I+u^{-1}\oL L^{-1})L$ implies
\begin{align*}
	LB(u)=(I+u^{-1}\oL L^{-1})^{-1}
	=\sum_{m\geqslant0}(-1)^mu^{-m}(\oL L^{-1})^m.
\end{align*}
	Using the relations $\oL=JLJ$ and $J^2=-I$, we obtain
	\begin{align*}
	\oL L^{-1}=-J(L\oL^{-1})J,
	\qquad
	(\oL L^{-1})^m=-J(L\oL^{-1})^mJ\quad(m\geqslant1).
	\end{align*}
Since $(JXJ)_{ii}=-X_{-i,-i}$ for
any even matrix $X$, we get
	\ben
	\str\ts DJXJ
	=-\sum_i(-1)^{\bi}q^{-2|i|}X_{-i,-i}
	=\str\ts DX.
	\een
Therefore,
	\begin{align*}
	\str\ts D(\oL L^{-1})^m=-C_m\quad(m\geqslant1).
	\end{align*}
	Noting that $\str\ts D=0$, substitute the series for $LB(u)$ into
	\eqref{eq:Z-LB} to come to \eqref{eq:generating}.
\epf

\section{Eigenvalues of the Gelfand invariants}
\label{sec:eg}

We start by recalling the highest weight theory
for the quantum queer superalgebra from
 \cite[Secs~2--4]{gjkk:hw} and adapt it to
our RLL presentation.

\subsection{Highest weight modules over $\U_q(\q_n)$}
\label{subsec:hwm}

Let $\epsilon_1,\ldots,\epsilon_n$ be the standard basis of
$\mathbb Z^n$. We choose $\epsilon_i-\epsilon_j$ with $i<j$ to denote both
the even and odd
positive roots of $\q_n$. The root lattice and the
positive root cone are
\ben
Q=\bigoplus_{i=1}^{n-1}\mathbb Z(\epsilon_i-\epsilon_{i+1}),
\qquad
Q_+=\sum_{i=1}^{n-1}\mathbb Z_{\geqslant0}
(\epsilon_i-\epsilon_{i+1}).
\een
Recall that $K_i = L_{ii}$ and $L_{-i,-i} = K_i^{-1}$ for $1\le i\le n$.
A weight $\mu$ specifies the simultaneous eigenvalues
$\mu(K_i)\in\mathbb C^\times$ of the even Cartan generators.
The corresponding weight space of a module $V$ is
\ben
V_\mu
=\{v\in V\ts |\ts K_iv=\mu(K_i)v\quad \text{for}\quad 1\le i\le n\}.
\een
We call $V$ a weight module if $V=\bigoplus_\mu V_\mu$.
For $\gamma\in Q$, write $\mu+\gamma$ for the weight given by
$(\mu+\gamma)(K_s)=q^{\gamma_s}\mu(K_s)$, and write $\mu\le\nu$
if $\nu=\mu+\gamma$ for some $\gamma\in Q_+$.
An element $x$ has \emph{root degree} $\gamma$ if
$K_sxK_s^{-1}=q^{\gamma_s}x$ for all $s$. In that case,
$
xV_\mu\subseteq V_{\mu+\gamma}.
$
Recall the notation \eqref{ab}.

\ble\label{lem:rootdegree}
	For $1\le s\le n$ and $a,b\in I_n$ we have
	\begin{equation}\label{eq:weight}
		K_sX_{ab}K_s^{-1}
		=q^{\delta_{s,|b|}-\delta_{s,|a|}}X_{ab},
	\end{equation}
where $X$ is any of the matrices $L,\ \overline L,\ A(u),\ B(u)$.
\ele

\bpf
The
$E_{ij}\otimes E_{kl}$ component of \eqref{RTT} is
\begin{equation}\label{eq:RLL-components}
	\begin{aligned}
		&(-1)^{(\bi+\bj)(\bk+\bl)}
		q^{\delta_{|j|,|l|}(1-2\bl)}L_{ij}L_{kl}
		-q^{\delta_{|i|,|k|}(1-2\bk)}L_{kl}L_{ij} \\
		&\quad=
		\ep(-1)^{\bi\bj+(\bi+\bj)\bk}
		\bigl(\mathbf{1}_{k<i\le l}-\mathbf{1}_{k\le j<l}\bigr)
		L_{il}L_{kj} \\
		&\qquad+
		\ep(-1)^{(1-\bi)(1-\bj)+(\bi+\bj)\bk}
		\Bigl(
		\mathbf{1}_{-l\le i<-k\le j}L_{-i,l}L_{-k,j}
		-\mathbf{1}_{i\le-l<j\le-k}L_{i,-l}L_{k,-j}
		\Bigr),
	\end{aligned}
\end{equation}
where $\mathbf{1}$ denotes the indicator of the subscript condition.
Set $i=j=s$, $k=a$, and $l=b$, with $a\le b$. Both indicators
in the last line of \eqref{eq:RLL-components} vanish, and
\ben
\bigl(\mathbf{1}_{a<s\le b}-\mathbf{1}_{a\le s<b}\bigr)
L_{sb}L_{as}
=\delta_{b,s}K_sL_{ab}-\delta_{a,s}L_{ab}K_s.
\een
Moving these two terms to the left and using the relation
\ben
q^{\delta_{s,|c|}(1-2\bar{c})}-\ep\delta_{c,s}
=q^{-\delta_{s,|c|}}
\qquad(c\in I_n),
\een
we obtain
\ben
q^{-\delta_{s,|b|}}K_sL_{ab}
=q^{-\delta_{s,|a|}}L_{ab}K_s.
\een
This proves \eqref{eq:weight} for the matrix $L$; the entries with $a>b$
are zero.

By \eqref{eq:bar-entries}, $\overline L_{ab}$ is a scalar
multiple of $L_{-a,-b}$ and hence has the same conjugation
factor as $L_{ab}$. The identity for $A(u)$ follows by linearity.
It can then be written in the
matrix form as
\ben
K_sA(u)K_s^{-1}=Q_s^{-1}A(u)Q_s,
\een
where $Q_s=\operatorname{diag}_{a\in I_n}(q^{\delta_{s,|a|}})$.
Taking inverses gives the same identity for $B(u)$.
\epf

For fixed $a,b\in I_n$, the equation~\eqref{eq:weight} shows that
$L_{ab}$ and $\overline L_{ab}$, whenever nonzero, have root degree
$\epsilon_{|b|}-\epsilon_{|a|}$. Every nonzero coefficient of
$A_{ab}(u)$ or $B_{ab}(u)$ has the same root degree. This degree is positive if $|a|>|b|$ and zero
if $|a|=|b|$.

Let $\U^0$ be the Cartan subalgebra generated by $K_i^{\pm1}$
and the odd elements $L_{-i,i}$, $1\le i\le n$.
Lemma~\ref{lem:rootdegree} shows that $K_s$ commutes with
$L_{-i,i}$, so $\U^0$ preserves every weight space.
Taking the $E_{-i,i}\otimes E_{-j,j}$ component in
\eqref{eq:RLL-components} gives
\begin{align}
	L_{-i,i}L_{-j,j}+L_{-j,j}L_{-i,i}
	&=0 \qquad (i\ne j),
	\label{eq:Cartan-commutation}\\[0.4em]
	(q+q^{-1})L_{-i,i}^2
	&=(q-q^{-1})(K_i^2-K_i^{-2}).
	\label{eq:odd-relations}
\end{align}

Let $V=V(\lambda)$ be an irreducible highest weight module
with the highest weight subspace $W=V_\lambda$, and write
$\kappa_i=\lambda(K_i)$. Then $W$ is a nonzero space and
\begin{equation}\label{eq:weight-parameters}
	K_i|_W=\kappa_i\ts \id_W,\qquad
	L_{ab}W=0 \quad (|a|>|b|),\qquad
	V=\U_q(\q_n)W.
\end{equation}
Let $\U^+$ and $\U^-$ denote the positive and negative root
subalgebras, respectively. By \cite[Theorem~2.3]{gjkk:hw},
multiplication gives a vector-space isomorphism
\begin{equation}\label{eq:triangular-decomposition}
	\U^-\otimes\U^0\otimes\U^+
	\longrightarrow \U_q(\q_n).
\end{equation}
Since the positive root generators annihilate $W$ and $\U^0$
preserves it, we have $V=\U^-W$. In particular, all weights
of $V$ lie in $\lambda-Q_+$.

It it clear that the space $W$ is an irreducible module over $\U^0$.
Restricting \eqref{eq:odd-relations} to $W$ gives
\begin{equation}\label{eq:odd-square-W}
	\left.L_{-i,i}^2\right|_W
	=\frac{q^2-1}{q^2+1}
	(\kappa_i^2-\kappa_i^{-2})\ts\id_W.
\end{equation}
Together with \eqref{eq:Cartan-commutation}, this makes $W$
an irreducible module over a finite-dimensional Clifford
superalgebra, implying that $W$ is finite-dimensional. Every even central
element $z$ restricts to an even $\U^0$-endomorphism of $W$,
so Schur's lemma gives
$z|_W=\chi_\lambda(z)\ts\id_W$.
By centrality, $z$ acts by the same scalar on $V$.

Finally, since $V$ has no weights above $\lambda$,
Lemma~\ref{lem:rootdegree} gives
\begin{equation}\label{eq:positive-vanishing}
	L_{ab}W=\overline L_{ab}W=A_{ab}(u)W=B_{ab}(u)W=0
	\qquad (|a|>|b|).
\end{equation}
For $|a|=|b|$, these entries preserve $W$.
Both assertions hold coefficientwise in $u^{-1}$.

\subsection{Identities for the inverse matrix}

Here we derive a few matrix relations which will be used in the proof of Theorem~\ref{thm:main}.
For any $1\le r\le n$ introduce the submatrices
\ben
\begin{alignedat}{2}
L^{[r]}&=(L_{ab})_{a,b\in I_r},&\qquad A^{[r]}(u)&=(A_{ab}(u))_{a,b\in I_r},\\
B^{[r]}(u)&=(A^{[r]}(u))^{-1},&\qquad
D^{[r]}&=\operatorname{diag}(q^{-2|a|})_{a\in I_r}.
\end{alignedat}
\een
Since the Olshanski $R$-matrix \eqref{S} preserves the multiset of absolute values of the two tensor
indices, restricting \eqref{RTT} to $I_r$ shows that $L^{[r]}$
satisfies the rank-$r$ RLL relation. The evaluated crossing identity \eqref{eq:evcentral} in rank $r$ therefore yields
\begin{equation}\label{eq:rank-crossing}
	(A^{[r]}(u))^{\st}D^{[r]}(B^{[r]}(u))^{\st}=Z_r(u)D^{[r]}.
\end{equation}
Here $Z_r(u)$ is central in the subalgebra generated by
$L^{[r]}$. The diagonal entries of
\eqref{eq:rank-crossing} have root degree
zero, and so they preserve the subspace $W$.

\ble\label{lem:restriction}
	For $a,b\in I_r$ and $w\in W$ we have
	\begin{equation}\label{eq:restriction}
		B_{ab}(u)w=B^{[r]}_{ab}(u)w.
	\end{equation}
\ele

\begin{proof}
	Fix $b\in I_r$ and $w\in W$. For $k\notin I_r$, we have
	$B_{kb}(u)w=0$ by \eqref{eq:positive-vanishing}. Therefore, the relation $A(u)B(u)=I$ implies
that
	\ben
	\sum_{k\in I_r}A_{ak}(u)B_{kb}(u)w=\delta_{ab}w
	\een
for any $a\in I_r$.
Hence, for any $c\in I_r$ we get
\ben
\sum_{a\in I_r}\sum_{k\in I_r}B^{[r]}_{ca}(u)A_{ak}(u)B_{kb}(u)w
=\sum_{k\in I_r}\big(\sum_{a\in I_r}B^{[r]}_{ca}(u)A_{ak}(u)\big)B_{kb}(u)w
=\sum_{a\in I_r}B_{ca}^{[r]}(u)\delta_{ab}w,
\een
which implies that
$
B_{cb}(u)w=B_{cb}^{[r]}(u)w
$
due to the relation $\sum\limits_{a\in I_r}B^{[r]}_{ca}(u)A_{ak}(u)=\de_{kc}$.
\end{proof}

Introduce the notation
\begin{equation}\label{eq:alpha-beta}
	\alpha_i=\frac{2(q^2\kappa_i^2+\kappa_i^{-2})}{q^2+1},
	\qquad
	\beta_i=\frac{2(\kappa_i^2+q^2\kappa_i^{-2})}{q^2+1},
\end{equation}
where $i=1,\dots,n$.
By \eqref{eq:odd-square-W}, we have
\begin{equation}\label{eq:odd-alpha-beta}
	L_{-i,i}^2|_W=\frac{\alpha_i-\beta_i}{2}\ts\id_W.
\end{equation}
Therefore,
\begin{align}
	&(\kappa_i^{-1}-u^{-1}\kappa_i)(\kappa_i-u^{-1}\kappa_i^{-1})\ts\id_W
	-u^{-1}L_{-i,i}^2|_W=(1-\alpha_i u^{-1}+u^{-2})\ts\id_W,
	\label{eq:local-denominator}\\[0.4em]
	&(\kappa_i-u^{-1}\kappa_i^{-1})(\kappa_i^{-1}-u^{-1}\kappa_i)\ts\id_W
	+u^{-1}L_{-i,i}^2|_W=(1-\beta_i u^{-1}+u^{-2})\ts\id_W.
	\label{eq:local-numerator}
\end{align}
Note that both polynomials in $u^{-1}$ occurring on the right hand sides are invertible in
$\mathbb C[[u^{-1}]]$.

\ble\label{lem:Cartan-entries}
	For any $1\le i\le n$ we have
	\begin{equation}\label{eq:Cartan-entries}
		\left.\begin{pmatrix}B_{-i,-i}(u)&B_{-i,i}(u)\\B_{i,-i}(u)&B_{ii}(u)\end{pmatrix}
		\right|_W
		=\frac{Z_i(u)|_W}{1-\beta_i u^{-1}+u^{-2}}
		\left.\begin{pmatrix}
			\kappa_i-u^{-1}\kappa_i^{-1}&-L_{-i,i}\\
			-u^{-1}L_{-i,i}&\kappa_i^{-1}-u^{-1}\kappa_i
		\end{pmatrix}\right|_W,
	\end{equation}
where the scalar entries on the right-hand matrix are understood as scalar
	multiples of $\id_W$.
\ele

\begin{proof}

	The entries of the $\{-i,~i\}$ block
	$$\begin{pmatrix}K_i^{-1}-u^{-1}K_{i}&L_{-i,i}\\u^{-1}L_{-i,i}&K_i-u^{-1}K_{i}^{-1}\end{pmatrix}$$
	 of $A^{[i]}$ preserve $W$, and
	their restrictions form the matrix
	\ben
	\left.\begin{pmatrix}
		\kappa_i^{-1}-u^{-1}\kappa_i&L_{-i,i}\\
		u^{-1}L_{-i,i}&\kappa_i-u^{-1}\kappa_i^{-1}
	\end{pmatrix}\right|_W.
	\een
	Consider the restriction of the $(-i,-i)$-entries of the matrices
on both sides of the relation
\ben
(A^{[i]}(u))^{\st}D^{[i]}(B^{[i]}(u))^{\st}=Z_i(u)D^{[i]}
\een
to the subspace $W$:
	\ben
	\sum_{k\in I_i}q^{-2|k|}(A^{[i]}(u))^{\st}_{-i,k}(B^{[i]}(u))^{\st}_{k,-i}\big |_W
=Z_i(u)\big |_W q^{-2|i|},
	\een
	which implies that
	\ben
\sum_{k\in \{-i,i\}}(A^{[i]}(u))^{\st}_{-i,k}(B^{[i]}(u))^{\st}_{k,-i}\big |_W=Z_i(u)\big |_W,
	\een
due to the fact that $(B^{[i]}(u))^{\st}_{k,-i}\big |_W=0$ for $|k|<i$.
	Similarly,
		\ben
	\sum_{k\in \{-i,i\}}(A^{[i]}(u))^{\st}_{i,k}(B^{[i]}(u))^{\st}_{k,i}\big |_W=Z_i(u)\big |_W,
	\een
while
	\ben
	\sum_{k\in \{-i,i\}}(A^{[i]}(u))^{\st}_{-i,k}(B^{[i]}(u))^{\st}_{k,i}\big |_W=0
\Fand
	\sum_{k\in \{-i,i\}}(A^{[i]}(u))^{\st}_{i,k}(B^{[i]}(u))^{\st}_{k,-i}\big |_W=0.
	\een
	Therefore, we have
		
	\begin{equation}
		\left.\begin{pmatrix}
			(A^{[i]}(u))^{\st}_{-i,-i}&	(A^{[i]}(u))^{\st}_{-i,i}\\
				(A^{[i]}(u))^{\st}_{i,-i}&	(A^{[i]}(u))^{\st}_{i,i}
		\end{pmatrix}\right|_W
		\left.\begin{pmatrix}
			(B^{[i]}(u))^{\st}_{-i,-i}&	(B^{[i]}(u))^{\st}_{-i,i}\\
			(B^{[i]}(u))^{\st}_{i,-i}&	(B^{[i]}(u))^{\st}_{i,i}
		\end{pmatrix}\right|_W
		=(Z_i(u)|_W)I_2,
	\end{equation}
	which is equivalent to
	\begin{equation}
		\left.\begin{pmatrix}
			(A^{[i]}(u))_{-i,-i}&	(A^{[i]}(u))_{i,-i}\\
			-(A^{[i]}(u))_{-i,i}&	(A^{[i]}(u))_{i,i}
		\end{pmatrix}\right|_W
		\left.\begin{pmatrix}
			(B^{[i]}(u))_{-i,-i}&	(B^{[i]}(u))_{i,-i}\\
			-(B^{[i]}(u))_{-i,i}&	(B^{[i]}(u))_{i,i}
		\end{pmatrix}\right|_W
		=(Z_i(u)|_W)I_2,
	\end{equation}
where $I_2$ denotes the $2\times 2$ identity matrix.
Hence,
		\begin{equation}\label{eq:restricted-crossing-block}
			\left.\begin{pmatrix}
			\kappa_i^{-1}-u^{-1}\kappa_i&u^{-1}L_{-i,i}\\
			-L_{-i,i}&\kappa_i-u^{-1}\kappa_i^{-1}
		\end{pmatrix}\right|_W
		\left.\begin{pmatrix}
			(B^{[i]}(u))_{-i,-i}&	(B^{[i]}(u))_{i,-i}\\
			-(B^{[i]}(u))_{-i,i}&	(B^{[i]}(u))_{i,i}
		\end{pmatrix}\right|_W
		=(Z_i(u)|_W)I_2.
	\end{equation}
By the identity \eqref{eq:local-numerator}, the matrix multiplication gives
	\begin{equation}\label{eq:local-crossing}
		\left.\begin{pmatrix}
			\kappa_i-u^{-1}\kappa_i^{-1}&-u^{-1}L_{-i,i}\\
			L_{-i,i}&\kappa_i^{-1}-u^{-1}\kappa_i
		\end{pmatrix}\right|_W
		\left.\begin{pmatrix}
			\kappa_i^{-1}-u^{-1}\kappa_i&u^{-1}L_{-i,i}\\
			-L_{-i,i}&\kappa_i-u^{-1}\kappa_i^{-1}
		\end{pmatrix}\right|_W
		=(1-\beta_i u^{-1}+u^{-2})I_2.
	\end{equation}
Since the series $Z_i(u)|_W$ is even
	and commutes with $L_{-i,i}|_W$,
we have
	\ben
	\left.\begin{pmatrix}
		(B^{[i]}(u))_{-i,-i}&	(B^{[i]}(u))_{i,-i}\\
		-(B^{[i]}(u))_{-i,i}&	(B^{[i]}(u))_{i,i}
	\end{pmatrix}\right|_W
	=\frac{Z_i(u)|_W}{1-\beta_i u^{-1}+u^{-2}}\left.\begin{pmatrix}
		\kappa_i-u^{-1}\kappa_i^{-1}&-u^{-1}L_{-i,i}\\
		L_{-i,i}&\kappa_i^{-1}-u^{-1}\kappa_i
	\end{pmatrix}\right|_W .
	\een
Finally, \eqref{eq:Cartan-entries} follows by the application of
Lemma~\ref{lem:restriction}.
\end{proof}

We point out two consequences of \eqref{eq:Cartan-entries}:
\begin{equation}\label{eq:b-values}
	B_{ii}(u)|_W=\frac{\kappa_i^{-1}-u^{-1}\kappa_i}{1-\beta_i u^{-1}+u^{-2}}Z_i(u)|_W,
	\qquad
	B_{-i,-i}(u)|_W=\frac{\kappa_i-u^{-1}\kappa_i^{-1}}{1-\beta_i u^{-1}+u^{-2}}Z_i(u)|_W.
\end{equation}
Our next goal is to express the sum
\ben
\sum_{\substack{k\in I_i\\k>-i}}
B_{ik}(u)L_{ki}
\big|_W
\een
in terms of the diagonal entries computed in
\eqref{eq:b-values}.

\ble\label{lem:sums}
	For any $1\le i\le n$ we have
	\begin{equation}\label{eq:R-sum}
		\begin{aligned}
			\sum_{\substack{k\in I_i\\k>-i}}B_{ik}(u)L_{ki}\Big|_W
			={}&\kappa_iB_{ii}(u)\big|_W\\
			&+(q^2-1)\sum_{r=1}^{i-1}q^{2(i-1-r)}
			\left(\left.\kappa_r(B_{rr}(u)-u^{-1}B_{-r,-r}(u))\right|_W-\id_W\right).
		\end{aligned}
	\end{equation}
\ele

\begin{proof}
	For $1\le r<i$, by \eqref{eq:component} we have
	\ben
			qL_{ri}B_{ir}(u)+\ep\sum_{r\le l<i}L_{rl}B_{lr}(u)
			=q B_{ir}(u)L_{ri}
			+\ep\sum_{r<l\le i}B_{il}(u)L_{li}.
	\een	
By Lemma \ref{lem:rootdegree} and the properties \eqref{eq:positive-vanishing}, this implies
\ben
\ep\ts \kappa_{r}B_{rr}(u)\big|_W=q \ts(B_{ir}(u)L_{ri})\big|_W
+\ep\big(\sum_{r<l\le i}B_{il}(u)L_{li}\big)\big|_W.
\een
Dividing by $q$ we get
	\begin{equation}
		(B_{ir}(u)L_{ri})\big|_W
		=(1-q^{-2})
		\big(\kappa_rB_{rr}(u)-\sum_{k=r+1}^{i}B_{ik}(u)L_{ki}\big)\Big|_W,
	\end{equation}
	which is equivalent to
		\begin{equation}
		\big(\sum_{k=r}^{i}B_{ik}(u)L_{ki}\big)
\Big|_W-q^{-2}\big(\sum_{k=r+1}^{i}B_{ik}(u)L_{ki}\big) \Big|_W
		=(1-q^{-2})	\kappa_rB_{rr}(u)\big|_W.
	\end{equation}
	 Multiplying by $q^{-2(r-1)}$ and summing over $1\le r<i$, we get
	\beq\label{eq:R-positive}
		\left.\left(\sum_{k=1}^{i}B_{ik}(u)L_{ki}\right)\right|_W-q^{-2(i-1)}\kappa_iB_{ii}(u)|_W
	=(1-q^{-2})\sum_{r=1}^{i-1}q^{-2(r-1)}	\kappa_rB_{rr}(u)|_W.
	\eeq
The relation \eqref{eq:component} implies
	\ben
		qL_{-ri}B_{i,-r}(u)+\ep\sum_{-r\le l<i}L_{-rl}B_{l,-r}(u)
		=-q^{-1} B_{i,-r}(u)L_{-ri}
		+\ep\sum_{-r<l\le i}B_{il}(u)L_{li}.
	\een
Using again Lemma \ref{lem:rootdegree} and the properties \eqref{eq:positive-vanishing},	
we derive
	\ben
	\ep\ts\big(\sum_{-r\le l\le r}L_{-rl}B_{l,-r}(u)\big)\Big|_W
		=-q^{-1}(B_{i,-r}(u)L_{-ri})\big|_W
		+\ep\ts\big(\sum_{-r<l\le i}B_{il}(u)L_{li}\big)\big|_W.
	\een	
Furthermore, by \eqref{eq:positive-vanishing} and the upper-triangularity of $L$ we have
\ben
	\ep\big(\sum_{-r\le l\le r}L_{-rl}B_{l,-r}(u)\big)\big|_W=	\ep\big(\sum_{-n\le l\le n}L_{-rl}B_{l,-r}(u)\big)\big|_W=\ep(LB(u))_{-r,-r}\big|_{W}.
\een	
The identity $A(u)B(u)=I$ implies
	\ben
	(LB(u))_{-r,-r}=1-u^{-1}(\oL B(u))_{-r,-r}.
	\een
	By the lower-triangularity of $\oL$ and \eqref{eq:positive-vanishing}, we get
\ben
(\oL B(u))_{-r,-r}\big|_W=(\oL_{-r,-r}B_{-r,-r}(u))\big|_W=-\kappa_r B_{-r,-r}(u)\big|_W.
\een
	Hence,
	\ben
	(LB(u))_{-r,-r}\big|_W=\id_W+u^{-1}\kappa_rB_{-r,-r}(u)\big|_W.
	\een
 Consequently,
	\begin{equation}\label{eq:R-negative}
		\begin{aligned}
			(B_{i,-r}(u)L_{-r,i})\big|_W
			=(q^2-1)\big(
			\sum_{k=-r+1}^{i}B_{ik}(u)L_{ki}\big|_W
			- \id_W-u^{-1}\kappa_rB_{-r,-r}(u)|_W\big),
		\end{aligned}
	\end{equation}	
	which is equivalent to
	\ben
	\sum_{k=-r}^{i}B_{ik}(u)L_{ki}\big|_W
	=q^2\sum_{k=-r+1}^{i}B_{ik}(u)L_{ki}\big|_W
	-(q^2-1)\big(\id_W+u^{-1}\kappa_rB_{-r,-r}(u)\big|_W\big).
	\een
		 Multiplying by $q^{2(i-1-r)}$ and summing over $1\le r<i$, we get
	\begin{align*}
		\sum_{k=-i+1}^{i}B_{ik}(u)L_{ki}\big|_W
		={}&q^{2(i-1)}\sum_{k=1}^{i}B_{ik}(u)L_{ki}\big|_W\\
		&-(q^2-1)\sum_{r=1}^{i-1}q^{2(i-1-r)}
		\big(\id_W+u^{-1}\kappa_rB_{-r,-r}(u)\big|_W\big).
	\end{align*}
The desired relation \eqref{eq:R-sum} now follows by applying \eqref{eq:R-positive}.
\end{proof}

\subsection{Calculation of the eigenvalues}

We will apply Theorem~\ref{thm:generating} to calculate the
eigenvalues of the queer Gelfand invariants \eqref{qgi}
in the irreducible highest wight modules. Recall the highest weight subspace $W$
of the module $V(\la)$, as
introduced in Section~\ref{subsec:hwm}. We start by calculating the eigenvalues of the series
$Z_i(u)$ defined in
\eqref{eq:rank-crossing}.

\bpr\label{prop:highest}
	For $1\le i\le n$ we have
	\begin{equation}\label{eq:rank-product}
		Z_i(u)|_W
		=\left(\prod_{r=1}^{i}\frac{1-\beta_r u^{-1}+u^{-2}}{1-\alpha_r u^{-1}+u^{-2}}\right)\ts\id_W.
	\end{equation}
\epr

\begin{proof}
	By the restriction of the $(i,i)$-entry of $B(u)A(u)=I$ to $W$, we get
	\ben
		\big(\sum_{k\in I_n}B_{ik}(u)L_{ki}\big)\Big|_W
	=\id_W-u^{-1}\big(\sum_{k\in I_n}B_{ik}(u)\oL_{ki}\big)\Big|_W.
	\een
This implies
	\begin{equation}\label{eq:BA}
		\sum_{k\in I_i}B_{ik}(u)L_{ki}\big|_W
		=\id_W+u^{-1}\kappa_i^{-1}B_{ii}(u)\big|_W,
	\end{equation}
due to the triangularity of $L$ and $\oL$, the properties \eqref{eq:positive-vanishing} and the
relation
\ben
(B(u)\oL)_{ii}\big|_W
	=(B_{ii}(u)\oL_{ii})\big|_W
	=-\kappa_i^{-1}B_{ii}(u)\big|_W.
\een
	By
	Lemma~\ref{lem:Cartan-entries}, we get
	\ben
		(B_{i,-i}(u)L_{-i,i})\big|_W
		=-\frac{u^{-1}}{1-\beta_i u^{-1}+u^{-2}}(Z_i(u)|_W)(L_{-i,i}^2|_W)
		=-\frac{u^{-1}(\alpha_i-\beta_i)}{2(1-\beta_i u^{-1}+u^{-2})}Z_i(u)\big|_W.
	\een
	Adding this term to the left hand side of \eqref{eq:R-sum} and comparing with \eqref{eq:BA},
	we come to the relation
\ben
	\begin{aligned}
		\id_W+u^{-1}\kappa_i^{-1}B_{ii}(u)\big|_W
		={}&(B_{i,-i}(u)L_{-i,i})\big|_W+\kappa_iB_{ii}(u)\big|_W\\
		&+(q^2-1)\sum_{r=1}^{i-1}q^{2(i-1-r)}
		\left(
		\left.\kappa_r\big(B_{rr}(u)-u^{-1}B_{-r,-r}(u)\big)\right|_W
		-\id_W
		\right),
	\end{aligned}
\een
which is equivalent to
\ben
\begin{aligned}
	&(B_{i,-i}(u)L_{-i,i})\big|_W
	+(\kappa_i-u^{-1}\kappa_i^{-1})B_{ii}(u)\big|_W\\
	&\qquad=
	\id_W
	-(q^2-1)\sum_{r=1}^{i-1}q^{2(i-1-r)}
	\left(
	\left.\kappa_r\big(B_{rr}(u)-u^{-1}B_{-r,-r}(u)\big)\right|_W
	-\id_W
	\right).
\end{aligned}
\een
Now use Lemma \ref{lem:Cartan-entries} and the relation \eqref{eq:local-denominator} to get
	\begin{equation}\label{eq:rank-sum}
		\begin{aligned}
			\frac{1-\alpha_i u^{-1}+u^{-2}}{1-\beta_i u^{-1}+u^{-2}}\ts Z_i(u)\big|_W
			={}& \id_W-(q^2-1)\sum_{r=1}^{i-1}q^{2(i-1-r)}\\[-2pt]
			&\hspace{8mm}\times
			\left(\left.\kappa_r(B_{rr}(u)-u^{-1}B_{-r,-r}(u))\right|_W- \id_W\right).
		\end{aligned}
	\end{equation}
This yields the recurrence relation
	\begin{equation}\label{eq:rank-difference}
		\begin{aligned}
			\frac{1-\alpha_{i+1}u^{-1}+u^{-2}}{1-\beta_{i+1}u^{-1}+u^{-2}}\ts Z_{i+1}(u)\big|_W
			={}&q^2\ts \frac{1-\alpha_iu^{-1}+u^{-2}}{1-\beta_iu^{-1}+u^{-2}}\ts Z_i(u)\big|_W\\
			&-(q^2-1)\ts\kappa_i\big(B_{ii}(u)-u^{-1}B_{-i,-i}(u)\big)\big|_W.
		\end{aligned}
	\end{equation}
	The formulas \eqref{eq:b-values} imply
\ben
	\kappa_i\big(B_{ii}(u)-u^{-1}B_{-i,-i}(u)\big)\big|_W
	=\frac{1-2u^{-1}\kappa_i^2+u^{-2}}{1-\beta_iu^{-1}+u^{-2}}\ts Z_i(u)\big|_W.
\een
	Finally, the definitions in \eqref{eq:alpha-beta} give the scalar identity
\ben
	q^2\ts (1-\alpha_iu^{-1}+u^{-2})-(q^2-1)(1-2u^{-1}\kappa_i^2+u^{-2})
	=1-\beta_iu^{-1}+u^{-2}.
\een
The substitution in \eqref{eq:rank-difference} then yields
	\begin{equation}\label{eq:rank-step}
		Z_{i+1}(u)\big|_W
		=\frac{1-\beta_{i+1}u^{-1}+u^{-2}}{1-\alpha_{i+1}u^{-1}+u^{-2}}\ts Z_i(u)\big|_W.
	\end{equation}
Taking into account
the base case, we now get \eqref{eq:rank-product}
	by an easy induction.
\end{proof}

To state our main theorem on the eigenvalues of central elements
of $\U_q(\q_n)$ in the highest weight modules, for any $r\geqslant 0$ introduce the polynomial
\beql{polpa}
P_r(a)=\sum_{h=0}^{\lfloor r/2\rfloor}
(-1)^h\binom{r-h}{h}a^{r-2h}
\eeq
in a variable $a$.

\bth\label{thm:main}
	Let $V(\lambda)$ be an irreducible highest weight
	$\U_q(\q_n)$-module with the highest weight parameters
	$\kappa_i$ as in \eqref{eq:weight-parameters}, and let
	$\chi_\lambda$ be its character on the even center. Then
	\begin{equation}\label{eq:main-product}
			\chi_\lambda(Z_n(u))=
			\prod_{i=1}^n\frac{1-\beta_i u^{-1}+u^{-2}}{1-\alpha_i u^{-1}+u^{-2}}.
	\end{equation}
Moreover, for every $m\geqslant 1$,
	\begin{equation}\label{eq:main-sum}
			\chi_\lambda(C_m)=\frac{2(-1)^m q^{-2n}}{q^2+1}
			\sum_{i=1}^n(\kappa_i^2-\kappa_i^{-2})P_{m-1}(\alpha_i)
			\prod_{j\ne i}\frac{\alpha_i-\beta_j}{\alpha_i-\alpha_j}.
	\end{equation}
Although individual summands in \eqref{eq:main-sum} may have poles
when some of the $\alpha_i$ coincide, the expression on the right hand side extends regularly
to all values of the parameters $\al_i$.
\eth

\begin{proof}
	Proposition~\ref{prop:highest} with $i=n$ gives
	\eqref{eq:main-product}. To derive \eqref{eq:main-sum},
	we first regard the $\alpha_i$ and $\beta_i$ as independent
	indeterminates and set $w=u+u^{-1}$. Then
	\ben
	\frac{1-\beta_i u^{-1}+u^{-2}}
	{1-\alpha_i u^{-1}+u^{-2}}
	=\frac{w-\beta_i}{w-\alpha_i}.
	\een
	The product of these factors tends to $1$ as $w\to\infty$ and
	has simple poles at $w=\alpha_i$. Computing the residue at each
	pole gives
	\begin{equation}\label{eq:partial}
		\prod_{i=1}^n\frac{w-\beta_i}{w-\alpha_i}
		=
		1+\sum_{i=1}^n
		\frac{\alpha_i-\beta_i}{w-\alpha_i}
		\prod_{j\ne i}\frac{\alpha_i-\beta_j}{\alpha_i-\alpha_j}.
	\end{equation}
Note that the polynomials \eqref{polpa} satisfy the recurrence relation
\begin{equation}\label{eq:P}
	P_{r+1}(a)=aP_r(a)-P_{r-1}(a)\quad(r\geqslant1),
\end{equation}
with $P_0(a)=1$ and $P_1(a)=a$.
Therefore,
	\ben
	\frac{1}{w-\alpha_i}
	=\frac{u^{-1}}{1-\alpha_i u^{-1}+u^{-2}}
	=\sum_{m\ge1}P_{m-1}(\alpha_i)u^{-m}.
	\een
Hence, for $m\ge1$, the coefficient of $u^{-m}$ in the product
	in \eqref{eq:main-product} equals
	\ben
	\sum_{i=1}^n
	(\alpha_i-\beta_i)P_{m-1}(\alpha_i)
	\prod_{j\ne i}\frac{\alpha_i-\beta_j}{\alpha_i-\alpha_j}.
	\een
	For the highest weight parameters \eqref{eq:alpha-beta} with pairwise
	distinct $\alpha_i$, equation~\eqref{eq:generating} identifies this
	coefficient with $(q^2-1)q^{2n}(-1)^m\chi_\lambda(C_m)$. Applying the relation
	\ben
	\alpha_i-\beta_i
	=\frac{2(q^2-1)}{q^2+1}
	(\kappa_i^2-\kappa_i^{-2}),
	\een
we derive \eqref{eq:main-sum} in this case. In the general case,
observe that the factor in
\eqref{eq:main-product} takes the form
\ben
\frac{1-\beta_i u^{-1}+u^{-2}}
{1-\alpha_i u^{-1}+u^{-2}}
=1+\frac{(\alpha_i-\beta_i)u^{-1}}
{1-\alpha_i u^{-1}+u^{-2}}
=1+(\alpha_i-\beta_i)
\sum_{r\ge1}P_{r-1}(\alpha_i)u^{-r}
\een
due to \eqref{eq:P}. Therefore the coefficient
$c_m$ of $u^{-m}$ in the product in \eqref{eq:main-product}
is a polynomial in the $\al_i$ and $\be_i$.
On the other hand, comparing the coefficients in \eqref{eq:partial}
gives the identity
\ben
c_m=
\sum_{i=1}^n
(\alpha_i-\beta_i)P_{m-1}(\alpha_i)
\prod_{j\ne i}\frac{\alpha_i-\beta_j}{\alpha_i-\alpha_j}
\een
for the rational functions in the $\al_i$, regarded as independent variables.
Therefore, the value of the right hand side of \eqref{eq:main-sum} extends to all values
of the $\al_i$ with this interpretation.
\end{proof}

\bex
	\label{exam:first-characters}
	Expanding \eqref{eq:main-product} to the second order and using
	\eqref{eq:generating} gives
	\begin{equation}\label{eq:first}
		\chi_\lambda(C_1)
		=-\frac{2q^{-2n}}{q^2+1}
		\sum_{i=1}^n(\kappa_i^2-\kappa_i^{-2}),
	\end{equation}
while for the quadratic term we have
	\begin{equation}\label{eq:second}
		\chi_\lambda(C_2)=\frac{q^{-2n}}{q^2-1}
		\Big(\sum_{i=1}^n\alpha_i(\alpha_i-\beta_i)
		+\sum_{i<j}(\alpha_i-\beta_i)(\alpha_j-\beta_j)\Big).
	\end{equation}
\eex

\begin{remark}
	\label{rem:classical-comparison}
	Consider the classical limit of the formulas of Theorem~\ref{thm:main}
as $q\to 1$. Set
	\ben
	q=e^{h},\qquad \kappa_i=e^{h\lambda_i},\qquad
	u=e^{2h v}
	\een
in \eqref{eq:main-product} and let $h\to 0$.
	By \eqref{eq:alpha-beta},
	\begin{align*}
		\alpha_i&=2+4h^2\lambda_i(\lambda_i+1)+O(h^4),\\[0.3em]
		\beta_i&=2+4h^2\lambda_i(\lambda_i-1)+O(h^4),\\[0.3em]
		u+u^{-1}&=2+4h^2v^2+O(h^4).
	\end{align*}
	Hence,
	\begin{equation}\label{eq:classical}
		Z_{\mathrm{cl}}(v):=\lim_{h\to0}\chi_\lambda(Z_n(u))
		=\prod_{i=1}^n
		\frac{v^2-\lambda_i(\lambda_i-1)}{v^2-\lambda_i(\lambda_i+1)}.
	\end{equation}
We thus recover the eigenvalue formulas for the Gelfand invariants for the
Lie superalgebra $\q_n$ appearing in
\cite[Proof of Lemma~8.9]{bk:mr}; see also \cite{gn:ap}. In the notation of \cite{gn:ap},
the formula
for the eigenvalues of the central elements $c_{2r+1}$ reads
	\begin{equation}\label{eq:classical-GN}
		\sum_{r\ge0}\chi_\lambda(c_{2r+1})v^{-2r-1}
		=v\left(1-\prod_{i=1}^n
		\frac{v^2-\lambda_i(\lambda_i+1)}{v^2-\lambda_i(\lambda_i-1)}\right)
		=v\bigl(1-Z_{\mathrm{cl}}(v)^{-1}\bigr),
	\end{equation}
which is a queer superalgebra version of the Perelomov--Popov formulas.
\end{remark}

\section{Quantum Liouville formula}
\label{sec:liouville}

The quantum Liouville formula
of Nazarov~\cite{n:qby}
is a useful instrument in understanding central elements
in the Yangians and universal enveloping algebras
associated with the general linear Lie algebras and superalgebras.
Its counterparts for the orthogonal and symplectic twisted Yangians have been
similarly useful in the applications to the classical Lie algebras; see \cite[Ch.~7]{m:yc}.
Quantum group versions of the Liouville formula were given in \cite{br:nb} and
they were applied in \cite{jlm:eq} for the evaluation of the eigenvalues of the
quantum Gelfand invariants in highest weight modules. Super-analogues of these results
for the general linear Lie superalgebra
were given in \cite{jlz:qb}.

Our goal is to obtain a queer version of the quantum Liouville formula
involving a suitable {\em quantum Berezinian} $b(v)$ as a series in $v^{-1}$.
We construct such a series here and establish its uniqueness; an explicit formula for $b(v)$
will be proved in Section~\ref{sec:explicit-berezinian}.

Recall the matrix notation introduced in Section~\ref{sec:se} and make use of
the coproduct
\ben
\De: \U_q(\wh\q_n)\to \U_q(\wh\q_n)\ot \U_q(\wh\q_n)
\een
on the superalgebra $\U_q(\wh\q_n)$; see \cite{cg:ta}. It can be defined
in the matrix form as
\begin{equation}\label{eq:loop-coproduct}
	\De:L(u)
	\to L^{[1,3]}(u)L^{[2,3]}(u),
\end{equation}
where we extend it to the map
\ben
\De:\U_q(\wh\q_n)\ot\End\CC^{n|n}\to\U_q(\wh\q_n)\ot\U_q(\wh\q_n)\ot\End\CC^{n|n},
\een
identical on the endomorphism factor.
The bracketed superscripts indicate the tensor positions;
the third position corresponds to the endomorphism factor.

Recall the series $z(u)$ as defined by the relation \eqref{eq:central}. It is clear
from the definition that it has the form
	\ben
	z(u)=1+\sum_{r\ge1}z_r u^{-r},
	\een
where the $z_r$	are even central elements of $\U_q(\wh\q_n)$.

\ble\label{lem:z-group-like}
We have the relation
	\begin{equation}\label{eq:z-group-like}
		\Delta(z(u))=z(u)\otimes z(u).
	\end{equation}
	\ele

\begin{proof}

	The constant coefficient $L^{(0)}$ of $L(u)$ is upper triangular with
	invertible diagonal entries. Its inverse is also upper triangular.
	The $(i,i)$-entry of the constant term of \eqref{eq:central} is therefore
	\ben
	L^{(0)}_{ii}D_{ii}(L^{(0)}_{ii})^{-1}=z_0D_{ii}.
	\een
	Since $D_{ii}$ is a nonzero scalar, this gives $z_0=1$.
	
The
coefficients of $L^{[13]}(u)$ and $L^{[23]}(u)$ belong to distinct tensor factors
and hence supercommute. Therefore, by applying the super-transposition we derive that
\ben
(L^{[13]}(u)L^{[23]}(u))^{\st}=L^{[23]}(u)^{\st}L^{[13]}(u)^{\st},
\een
and
\ben
\bigl((L^{[13]}(u)L^{[23]}(u))^{-1}\bigr)^{\st}
=(L^{[13]}(u)^{-1})^{\st}(L^{[23]}(u)^{-1})^{\st}.
\een
Now apply the coproduct map to both sides of
	\eqref{eq:central} to get
	\begin{align*}
		\Delta(z(u))D
		&=L^{[23]}(u)^{\st}L^{[13]}(u)^{\st}D
		(L^{[13]}(u)^{-1})^{\st}(L^{[23]}(u)^{-1})^{\st}\\
		&=L^{[23]}(u)^{\st}\bigl((z(u)\otimes1)D\bigr)
		(L^{[23]}(u)^{-1})^{\st}\\
		&=(z(u)\otimes z(u))D.
	\end{align*}
The last equality holds since
the series $z(u)$ is even and central.
\end{proof}

Rewrite the relation \eqref{eq:main-product} in the form
\begin{equation}\label{eq:z-character-u}
	\chi_\lambda\bigl(\ev(z(u))\bigr)
	=\prod_{i=1}^n
	\frac{u+u^{-1}-\beta_i}{u+u^{-1}-\alpha_i}.
\end{equation}
Define the formal Laurent series $\phi(v)$ in $v$ by the relations
\begin{equation}\label{eq:phi}
	\phi(v)+\phi(v)^{-1}
	=\frac{2(q^2v+v^{-1})}{q^2+1},
	\qquad
	\phi(v)=\frac{2q^2}{q^2+1}v+O(v^{-1}).
\end{equation}
Here and below we use the symbol $O(v^{-1})$ to indicate an element
of $v^{-1}\CC[[v^{-1}]]$. Note that the series $\phi(v)$ is determined uniquely by
the conditions \eqref{eq:phi}. Since \(\phi(v)^{-1}=O(v^{-1})\),
the composition \(z(\phi(v))\) is well defined as a formal series in $v^{-1}$.

For each $i=1,\dots,n$ we have the factorizations
\begin{align*}
	q^2v+v^{-1}-q^2\kappa_i^2-\kappa_i^{-2}
	&=q^2v^{-1}(v-\kappa_i^2)(v-q^{-2}\kappa_i^{-2}),\\[0.4em]
	q^2v+v^{-1}-\kappa_i^2-q^2\kappa_i^{-2}
	&=q^2v^{-1}(v-q^{-2}\kappa_i^2)(v-\kappa_i^{-2}).
\end{align*}
Together with \eqref{eq:alpha-beta}, they turn
\eqref{eq:z-character-u} into
\begin{equation}\label{eq:z-character-phi}
	\chi_\lambda\bigl(\ev(z(\phi(v)))\bigr)
	=\prod_{i=1}^n
	\frac{(v-q^{-2}\kappa_i^2)(v-\kappa_i^{-2})}
	{(v-\kappa_i^2)(v-q^{-2}\kappa_i^{-2})}.
\end{equation}

According to \cite[Lemma~4.1]{jn:as},
the Jones--Nazarov $R$-matrix satisfies the relation
	\beql{rem:phi-origin}
	S_{21}(w,u)S(u,w)
	=\left(1-\frac{\ep^2uw}{(u-w)^2}
	-\frac{\ep^2uw}{(uw-1)^2}\right)I,
	\eeq
	where $S_{21}(w,u)=PS(w,u)P$; see also \cite{lmz:ce}.
The scalar factor vanishes if and only if
	\ben
	\bigl(u+u^{-1}-w-w^{-1}\bigr)^2
	=\ep^2\bigl((u+u^{-1})(w+w^{-1})-4\bigr).
	\een
	This relation holds under the substitution
	\ben
	u+u^{-1}=\frac{2(q^2v+v^{-1})}{q^2+1},\qquad
	w+w^{-1}=\frac{2(q^4v+q^{-2}v^{-1})}{q^2+1}.
	\een
With the notation used in \eqref{eq:phi} we have
	\ben
	u=\phi(v),\qquad w=\phi(q^2v).
	\een
Observe that the right hand side of the
formula \eqref{eq:z-character-phi} can be written as the ratio of two rational functions
\beq\label{eq:z-character-phi_re}
\prod_{i=1}^n
	\frac{q^2v-\kappa_i^2}{q^2v-\kappa_i^{-2}}
\Fand
\prod_{i=1}^n
	\frac{v-\kappa_i^2}{v-\kappa_i^{-2}}.
\eeq

\bth\label{thm:liouville}
	There exists a unique formal series
	\ben
	b(v)=1+\sum_{r\ge1}b^{(r)}v^{-r}
	\een
with coefficients in $\U_q(\wh\q_n)$
satisfying the relation
	\begin{equation}\label{eq:liouville}
			b(q^2v)=z(\phi(v))\ts b(v).
	\end{equation}
The coefficients $b^{(r)}$ are even and central, and under the coproduct map we have
	\begin{equation}\label{eq:b-group-like}
		\Delta(b(v))=b(v)\otimes b(v).
	\end{equation}
\eth

\begin{proof}
	Write
	\ben
	z(\phi(v))=1+\sum_{r\ge1}f_rv^{-r}.
	\een
	Each $f_r$ is a finite linear combination of coefficients of $z(u)$,
	and is therefore even and central. Comparing the coefficient of
	$v^{-r}$ in the first equation of \eqref{eq:liouville} gives
	\ben
	(q^{-2r}-1)b^{(r)}=\sum_{a=1}^r f_a\ts b^{(r-a)},\qquad b^{(0)}:=1.
	\een
Therefore, the recurrence
	\begin{equation}\label{eq:b-recursion}
		b^{(r)}=\frac{1}{q^{-2r}-1}
		\sum_{a=1}^r f_a\ts b^{(r-a)}
		\qquad(r\ge1)
	\end{equation}
yields a unique solution. The induction on $r$ proves that
	all its coefficients are even and central.
	
	By Lemma~\ref{lem:z-group-like}, applying the coproduct to the defining
	equation gives
	\ben
	\Delta(b(q^2v))
	=(z(\phi(v))\otimes z(\phi(v)))\Delta(b(v)).
	\een
On the other hand, by \eqref{eq:liouville} we have
	\ben
	b(q^2v)\otimes b(q^2v)
	=(z(\phi(v))\otimes z(\phi(v)))(b(v)\otimes b(v)).
	\een
The coefficient recurrence \eqref{eq:b-recursion} proves
	uniqueness over the tensor product algebra as well. Therefore
	\eqref{eq:b-group-like} follows.
\end{proof}

\bco\label{cor:evalu}
The images of the coefficients of the series $b(v)$
under the evaluation homomorphism \eqref{evexp}
are even central
	elements of $\U_q(\q_n)$. Their eigenvalues on the irreducible highest
	weight module $V(\lambda)$ are found by
	\begin{equation}\label{eq:b-character}
			\chi_\lambda\bigl(\ev(b(v))\bigr)
			=\prod_{i=1}^n\frac{v-\kappa_i^2}{v-\kappa_i^{-2}}.
	\end{equation}
\eco

\bpf
Since the evaluation map $\ev$ is surjective, the coefficients of $\ev(b(v))$
are even and central. Set
\ben
R_\lambda(v)
=\prod_{i=1}^n\frac{v-\kappa_i^2}{v-\kappa_i^{-2}}.
\een
By \eqref{eq:z-character-phi_re},
\ben
\frac{R_\lambda(q^2v)}{R_\lambda(v)}
=\chi_\lambda\bigl(\ev(z(\phi(v)))\bigr).
\een
Thus $R_\lambda(v)$ and $\chi_\lambda(\ev(b(v)))$
satisfy the same relation \eqref{eq:liouville}.
Both of them have the constant term $1$ thus implying
\eqref{eq:b-character}.
\epf

\bpr\label{prop:b-Gelfand}
	The coefficients of $b(v)$ and $z(u)$ generate the same central
	subalgebra of the quantum loop superalgebra. Moreover, the images $\ev(b^{(r)})$
under the evaluation map and the Gelfand invariants generate the same central subalgebra of
$\U_q(\q_n)$:
	\begin{equation}\label{eq:b-Gelfand-algebra}
		\mathbb C[\ev(b^{(r)})\ts|\ts r\ge1]
		=\mathbb C[C_m \ts|\ts m\ge1].
	\end{equation}
\epr

\begin{proof}
Recall the expansions
	\ben
	z(u)=1+\sum_{r\ge1}z_r u^{-r},\qquad
	z(\phi(v))=1+\sum_{r\ge1}f_r v^{-r},\qquad
	b(v)=1+\sum_{r\ge1}b^{(r)}v^{-r}.
	\een
	We show first that the coefficients $z_r$ and $f_r$ generate
	the same subalgebra. By \eqref{eq:phi},
	\ben
	\phi(v)^{-s}
	=\left(\frac{q^2+1}{2q^2}\right)^s v^{-s}
	+O(v^{-s-2}).
	\een
Observe that only the terms with $s\le r$ contribute to the coefficient
	of $v^{-r}$
	in the expansion
	\ben
	z(\phi(v))=1+\sum_{s\ge1}z_s\phi(v)^{-s}.
	\een
	The term with $s=r$ contributes
	\ben
	\left(\frac{q^2+1}{2q^2}\right)^r z_r,
	\een
	and the remaining contributions are linear combinations of
	$z_1,\ldots,z_{r-1}$. Thus $f_r$ is a linear combination of
	$z_1,\ldots,z_r$ with a nonzero coefficient of $z_r$.
This shows that
	\ben
	\mathbb C[f_1,\ldots,f_r]
	=\mathbb C[z_1,\ldots,z_r]
	\qquad(r\ge1).
	\een
Furthermore, separating the term containing $f_r$ in
	\eqref{eq:b-recursion} gives
	\ben
	(q^{-2r}-1)\ts b^{(r)}
	=f_r+\sum_{a=1}^{r-1}f_a\ts  b^{(r-a)}.
	\een
The induction on $r$ expresses $b^{(r)}$
	as a polynomial in $f_1,\ldots,f_r$.
	Conversely, solving the same identity for $f_r$ gives
	\ben
	f_r=(q^{-2r}-1)\ts b^{(r)}
	-\sum_{a=1}^{r-1}f_a\ts  b^{(r-a)}.
	\een
Consequently, we can conclude that
	\beql{gener}
	\mathbb C[b^{(1)},\ldots,b^{(r)}]
	=\mathbb C[f_1,\ldots,f_r]
	=\mathbb C[z_1,\ldots,z_r]
	\qquad(r\ge1).
	\eeq
	Hence the coefficients of $b(v)$ and $z(u)$ generate
	the same central subalgebra.
	
	Finally, \eqref{eq:generating} gives
	\ben
	\ev(z(u))
	=1+(q^2-1)\ts q^{2n}
	\sum_{r\ge1}(-1)^r C_r u^{-r}.
	\een
	Comparing coefficients yields
	\ben
	\ev(z_r)=(q^2-1)\ts q^{2n}(-1)^r C_r.
	\een
Hence, applying the evaluation homomorphism $\ev$ to the generators
of the algebras in \eqref{gener}, we get
	\ben
	\mathbb C[\ev(b^{(r)})\ts |\ts r\ge1]
	=\mathbb C[\ev(z_r)\ts |\ts r\ge1]
	=\mathbb C[C_r\ts |\ts r\ge1],
	\een
	as required.
\end{proof}

\bex\label{exam:lead}
	The leading term of $\phi(v)$ and \eqref{eq:b-recursion} give
	\[
	b^{(1)}=-\frac{q^2+1}{2(q^2-1)}z_1,
	\qquad
	\ev(b^{(1)})=\frac{q^2+1}{2}q^{2n}C_1.
	\]
	By \eqref{eq:first},
	\[
	\chi_\lambda\bigl(\ev(b^{(1)})\bigr)
	=-\sum_{i=1}^n(\kappa_i^2-\kappa_i^{-2}),
	\]
	in agreement with the coefficient of $v^{-1}$ in
	\eqref{eq:b-character}.
\eex

\section{Quantum queer Berezinian}
\label{sec:explicit-berezinian}

Here we give an explicit formula for the series $b(v)$ whose existence was
established in Theorem~\ref{thm:liouville}; see Theorem~\ref{thm:explicit-berezinian} below.
We believe that $b(v)$ can be regarded as a queer version of the quantum Berezinian.

\subsection{Block Gauss decomposition}
\label{subsec:bgd}

We will use the notation $K_i=L_{ii}^{(0)}$, $i=1,\dots,n$, for the elements of the quantum queer loop superalgebra;
this is consistent with the earlier notation $K_i=L_{ii}$ for the embedded
quantum queer superalgebra.

For ordered lists of indices $A$ and $B$ belonging to $I_n$, write
\ben
L_{A,B}(u)=\bigl(L_{ab}(u)\bigr)_{a\in A,\ b\in B},
\een
with rows and columns arranged in the specified orders.
For $1\le i\le n$, let $\mathcal J_i=(-i,i)$ be the ordered
pair of indices, and recall the index set
$I_{i-1}=\{-(i-1),\ldots,-1,1,\ldots,i-1\}$, with $I_0$ being empty.
Set
\begin{equation}\label{eq:paired-schur}
		H_i(u)=L_{\mathcal J_i\mathcal J_i}(u)
		-L_{\mathcal J_iI_{i-1}}(u)L_{I_{i-1}I_{i-1}}(u)^{-1}
		L_{I_{i-1}\mathcal J_i}(u).
\end{equation}
For $i=1$ the second term is absent. The order within $	\mathcal J_i$ is
$(-i,i)$, with parity sequence $(1,0)$. For this parity order, the super-transposition takes the form
\eqref{stratwo}.
The inverse in \eqref{eq:paired-schur} exists formally because
$L_{I_{i-1},I_{i-1}}(u)$ has an upper triangular constant term
with invertible diagonal entries.

For the block matrix calculations, we will order the canonical basis of the
$\ZZ_2$-graded vector space $\CC^{n|n}$ as
$(e_{-1},e_1,e_{-2},e_2,\dots,e_{-n},e_n)$, with the parity
sequence $(1,0,1,0,\dots,1,0)$. Accordingly, we will rewrite the relevant matrices
in the new basis and adjust the super-transposition.
In particular,
\begin{equation}\label{eq:paired-D}
	D=\operatorname{diag}(q^{-2}I_2,q^{-4}I_2,\ldots,q^{-2n}I_2).
\end{equation}

In a closely related work by Chang and Wang devoted to the
queer Yangian, they showed that the diagonal
blocks in the block Gauss decomposition satisfy the rank-one RTT
relation and that the coefficients of distinct diagonal blocks
supercommute \cite[Theorem~4.1 and Lemma~4.2]{cw:dp}.
The following lemma establishes the corresponding properties
for the quantum queer loop superalgebra.

\ble\label{lem:schur-rtt}
	Each $H_i(u)$ satisfies the rank-one RTT relation \eqref{RTTuv}. The entries
	of $H_i(u)$ and $H_j(v)$ supercommute when $i\ne j$. Moreover,
	\begin{equation}\label{eq:schur-leading}
		H_i(u)=\begin{pmatrix}K_i^{-1}&*\\0&K_i\end{pmatrix}
		+O(u^{-1}).
	\end{equation}
	Consequently, there exists an even series $z_{H_i}(u)=1+O(u^{-1})$,
	central in the subalgebra generated by the coefficients of $H_i$, such
	that
	\begin{equation}\label{eq:schur-crossing}
		H_i(u)^{\st}\bigl(H_i(u)^{-1}\bigr)^{\st}
		=z_{H_i}(u)I_2.
	\end{equation}
\ele

\begin{proof}
	We first prove the RTT and supercommutation proprties by
	a successive elimination of pairs of indices. The case $n=1$
	requires no elimination. For $n>1$, write $L(u)$
in the block form
	\begin{equation}\label{eq:block-step}
		\begin{gathered}
			L(u)=
			\begin{pmatrix}
				A(u)&B(u)\\
				C(u)&D(u)
			\end{pmatrix},
			\qquad
			A(u)=L_{\mathcal J_1,\mathcal J_1}(u),
		\end{gathered}
	\end{equation}
and set
\ben
T(u)=D(u)-C(u)A(u)^{-1}B(u).
\een
Then $A(u)=H_1(u)$, while $T(u)$ is the corresponding Schur complement.
	By its definition \eqref{jns}, the Jones--Nazarov $R$-matrix
$S(u,v)$ preserves the multiset
	of the absolute values of its two tensor indices. Restricting
	 the RTT relation to the pair
	$\mathcal J_1$ therefore gives the rank-one RTT relation
	for $A(u)$.

	Since $L(u)$ and $A(u)$ are invertible, the block inverse
	formula shows that $T(u)$ is invertible and that the
	lower-right block of $L(u)^{-1}$ is $T(u)^{-1}$.
	Inverting the RTT relation gives
	\ben
	L_1(u)^{-1}L_2(v)^{-1}S(u,v)^{-1}
	=S(u,v)^{-1}L_2(v)^{-1}L_1(u)^{-1}.
	\een
 Let $S_{n-1}(u,v)$ denote the restriction of $S(u,v)$
	to the remaining pairs in both auxiliary spaces.
	The restriction of $S(u,v)^{-1}$ to the same subspace
	is then $S_{n-1}(u,v)^{-1}$.
	Restricting the inverse RTT relation then gives
	\ben
	T_1(u)^{-1}T_2(v)^{-1}S_{n-1}(u,v)^{-1}
	=
	S_{n-1}(u,v)^{-1}T_2(v)^{-1}T_1(u)^{-1}.
	\een
	Taking inverses yields
	\ben
	T_1(u)T_2(v)S_{n-1}(u,v)
	=
	S_{n-1}(u,v)T_2(v)T_1(u).
	\een
	Hence $T(u)$ satisfies the required lower-rank RTT relation.
	
As the next step, we show that the entries of the matrices $A(v)$ and $T(u)$
	supercommute. Denote by
	$Y(u)$ the inverse $L(u)^{-1}$ of $L(u)$. Then we have
	\begin{equation}\label{eq:mixed-for-schur}
		L_2(v)S(u,v)Y_1(u)
		=
		Y_1(u)S(u,v)L_2(v).
	\end{equation}
Taking the components with $a,b\in\mathcal J_1$ and
$c,d\in I_n$ satisfying $|c|,|d|>1$ in
\eqref{eq:mixed-for-schur}, we obtain
\ben
L_{ab}(v)Y_{cd}(u)
=
(-1)^{(\ba+\bb)(\bar{c}+\bar{d})}
Y_{cd}(u)L_{ab}(v).
\een
Since the lower-right block of $Y(u)$ is $T(u)^{-1}$,
this gives
\ben
A_2(v)T_1(u)^{-1}=T_1(u)^{-1}A_2(v),
\een
and hence
\ben
A_2(v)T_1(u)=T_1(u)A_2(v),
\een
completing the step.

	We will now repeat the same argument, replacing $L(u)$ with $T(u)$.
The successive eliminations of
	$\mathcal J_1,\dots,\mathcal J_{i-1}$ will give
	the Schur complement $H_i(u)$ in \eqref{eq:paired-schur}.
	It follows by induction that each $H_i(u)$ satisfies
	the rank-one RTT relation and that the coefficients
	of distinct $H_i(u)$ supercommute.
	
Finally, $H_i(u)$ satisfies the rank-one RTT relation,
and \eqref{eq:schur-leading} shows that its constant term
is an upper triangular matrix with mutually inverse diagonal entries.
Applying the rank-one case of \eqref{eq:central}, where
$D=q^{-2}I_2$, we get \eqref{eq:schur-crossing}.
The coefficients of $z_{H_i}(u)$ are even and central
in the subalgebra generated by the coefficients of $H_i(u)$.
Comparing the constant terms in the $(2,2)$-entry of
\eqref{eq:schur-crossing} gives $K_iK_i^{-1}=1$ on the left,
so that $z_{H_i}(u)=1+O(u^{-1})$.
\end{proof}

\subsection{Factorization of the central series $z(u)$}

For $n=2$, write the block Gauss decomposition as
\begin{equation}\label{eq:rank-two-gauss}
	L(u)=
	\begin{pmatrix}
		I_2&0\\
		F_{21}(u)&I_2
	\end{pmatrix}
	\begin{pmatrix}
		H_1(u)&0\\
		0&H_2(u)
	\end{pmatrix}
	\begin{pmatrix}
		I_2&E_{12}(u)\\
		0&I_2
	\end{pmatrix}.
\end{equation}
Here $H_1(u),H_2(u)$ are the Schur complements defined in
\eqref{eq:paired-schur}, and $E_{12}(u),F_{21}(u)$ are
$2\times2$ matrices.

\ble\label{lem:rank-two-crossing}
	For $n=2$, the Gauss blocks satisfy the relations
\beql{eq:rank-two-FH}
		(F_{21}(u)H_1(u))^{\st}
		=qH_1(u)^{\st}F_{21}(u)^{\st},
\eeq
and
\beql{eq:rank-two-FHE}
		(F_{21}(u)H_1(u)E_{12}(u))^{\st}
		-q(H_1(u)E_{12}(u))^{\st}F_{21}(u)^{\st}
		=(z_{H_1}(u)-1)H_2(u)^{\st}.
\eeq
Hence,
	\beql{factorz}
	z(u)=z_{H_1}(u)z_{H_2}(u).
	\eeq
\ele

\begin{proof}

	For an even matrix series $X(u)$, let $X^{[1]}(u)$ and
	$X^{[2]}(u)$ denote its embeddings in the first and second
	matrix tensor factors as in \eqref{tenpraff}, although we now use the
superscripts instead of subscripts.
All tensor products within the
	$1|1$ blocks are graded.
	
	Let $e_{ab}$ denote the matrix units for the block labels,
	and let $X\boxtimes e_{ab}$ denote the block matrix with
	$X$ in the position $(a,b)$ and zero elsewhere. With
	$I=I_2\otimes I_2$, the rank-two $R$-matrix is
	\begin{equation}
		\begin{aligned}
			S_2^{12}(u,v)
			{}&=S_1^{12}(u,v)\boxtimes
			(e_{11}\otimes e_{11}+e_{22}\otimes e_{22})+I\boxtimes
			(e_{11}\otimes e_{22}+e_{22}\otimes e_{11})\\
			&+\bigl(S_1^{12}(u,v)-qI\bigr)
			\boxtimes(e_{12}\otimes e_{21})+\bigl(S_1^{12}(u,v)-q^{-1}I\bigr)
			\boxtimes(e_{21}\otimes e_{12}).
		\end{aligned}
	\end{equation}
	We use the RTT relation in the form
	\ben
	L^{[1]}(u)L^{[2]}(v)S_2^{12}(u,v)
	=
	S_2^{12}(u,v)L^{[2]}(v)L^{[1]}(u).
	\een
	Let $P$ be the graded permutation on
	$\mathbb C^{1|1}\otimes\mathbb C^{1|1}$, and put
	\ben
	Q=P^{\ts\st_2},
	\qquad
	S_1^{21}(v,u)=PS_1^{12}(v,u)P,
	\een
where $\st_2$ denotes the super-transposition with respect to the second copy of $\End\CC^{1|1}$.
	The rank-one matrix formulas give
	\begin{align}
	\non
			S_1^{21}(v,u)+S_1^{12}(u,v)&=(q+q^{-1})I,\\
			Q\bigl(S_1^{12}(u,v)-qI\bigr)^{\st_2}&=0,
\label{eq:rank-one-contractions}\\
			QX^{[1]}(u)
			&=
			Q\bigl(X^{[2]}(u)\bigr)^{\st_2}
			\qquad\text{for any even matrix series }X(u).
\non
		\end{align}
Note also that $QX^{[2]}=0$ implies $X=0$.

Now we prove \eqref{eq:rank-two-FH}.
	The coefficient of $e_{21}\otimes e_{11}$ in the block
	RTT relation is
	\begin{multline}
		F_{21}^{[1]}(u)H_1^{[1]}(u)H_1^{[2]}(v)
		S_1^{12}(u,v)\\[0.4em]
		{}=H_1^{[2]}(v)F_{21}^{[1]}(u)H_1^{[1]}(u)+
		\bigl(S_1^{12}(u,v)-q^{-1}I\bigr)
		F_{21}^{[2]}(v)H_1^{[2]}(v)H_1^{[1]}(u).
\non
	\end{multline}
	Using the rank-one RTT relation
	\ben
	H_1^{[1]}(u)H_1^{[2]}(v)S_1^{12}(u,v)
	=
	S_1^{12}(u,v)H_1^{[2]}(v)H_1^{[1]}(u)
	\een
	and cancelling $H_1^{[1]}(u)$ on the right, we obtain
	\ben
		H_1^{[2]}(v)F_{21}^{[1]}(u)
		=
		\Bigl(
		F_{21}^{[1]}(u)S_1^{12}(u,v)-
		\bigl(S_1^{12}(u,v)-q^{-1}I\bigr)
		F_{21}^{[2]}(v)
		\Bigr)H_1^{[2]}(v).
	\een
	Interchanging the matrix tensor factors and the parameters,
	and then using the first identity in
	\eqref{eq:rank-one-contractions}, we derive
	\begin{multline}
			H_1^{[1]}(u)F_{21}^{[2]}(v)
			-q^{-1}F_{21}^{[2]}(v)H_1^{[1]}(u)\\
=\Bigl(
			\bigl(S_1^{12}(u,v)-qI\bigr)F_{21}^{[1]}(u)
			-F_{21}^{[2]}(v)\bigl(S_1^{12}(u,v)-qI\bigr)
			\Bigr)H_1^{[1]}(u).
\non
		\end{multline}
Now	apply the super-transposition $\st_2$ and multiply from the left by $Q$.
 By equation \eqref{eq:rank-one-contractions}, the transformed right-hand
	side is
	\ben
	Q\bigl(S_1^{12}(u,v)-qI\bigr)^{\st_2}
	\Bigl(
	F_{21}^{[1]}(u)
	-\bigl(F_{21}^{[2]}(v)\bigr)^{\st_2}
	\Bigr)H_1^{[1]}(u)=0.
	\een
	Consequently,
	\ben
	QH_1^{[1]}(u)\bigl(F_{21}^{[2]}(v)\bigr)^{\st_2}
	=
	q^{-1}Q\bigl(F_{21}^{[2]}(v)\bigr)^{\st_2}
	H_1^{[1]}(u).
	\een
	Setting $v=u$, the last identity in
	\eqref{eq:rank-one-contractions} then gives
	\beq\label{eq:QFH}
	QF_{21}^{[1]}(u)H_1^{[1]}(u)
	=
	qQH_1^{[1]}(u)
	\bigl(F_{21}^{[2]}(u)\bigr)^{\st_2},
	\eeq
which is equivalent to
	\[
	Q\Bigl(
	\bigl(F_{21}^{[2]}(u)H^{[2]}_1(u)\bigr)^{\st_2}
	-qH^{[2]}_1(u)^{\st_2}F^{[2]}_{21}(u)^{\st_2}
	\Bigr)=0,
	\]
and
	\eqref{eq:rank-two-FH} follows.

As the next step, we derive
the exchange relation between $E_{12}(u)$ and $F_{21}(v)$.
Using \eqref{eq:rank-two-gauss} and taking the
	$e_{12}\otimes e_{21}$ coefficient of the RTT relation, we get
	\beql{disp}
	\begin{aligned}
		&\Bigl[
		H_1^{[1]}(u)E_{12}^{[1]}(u),
		F_{21}^{[2]}(v)H_1^{[2]}(v)
		\Bigr]\\
		&\quad=
		\bigl(S_1^{12}(u,v)-qI\bigr)H_1^{[2]}(v)
		\Bigl(
		H_2^{[1]}(u)
		+F_{21}^{[1]}(u)H_1^{[1]}(u)E_{12}^{[1]}(u)
		\Bigr)\\
		&\qquad-
		H_1^{[1]}(u)
		\Bigl(
		H_2^{[2]}(v)
		+F_{21}^{[2]}(v)H_1^{[2]}(v)E_{12}^{[2]}(v)
		\Bigr)
		\bigl(S_1^{12}(u,v)-qI\bigr).
	\end{aligned}
	\eeq
	To simplify the terms containing $F_{21}$ and $E_{12}$,
	we use the $e_{11}\otimes e_{21}$ coefficient of the
	same RTT relation. After multiplication from the left
	by $H_1^{[1]}(u)^{-1}$, we come to the relation
	\begin{multline}
		H_1^{[1]}(u)^{-1}
		\Bigl(
		F_{21}^{[2]}(v)H_1^{[2]}(v)H_1^{[1]}(u)
		+\bigl(S_1^{12}(u,v)-qI\bigr)
		H_1^{[2]}(v)F_{21}^{[1]}(u)H_1^{[1]}(u)
		\Bigr)\\[0.4em]
		{}=
		F_{21}^{[2]}(v)H_1^{[2]}(v)S_1^{12}(u,v).
\label{honef}
	\end{multline}
By Lemma~\ref{lem:schur-rtt} we have
	\beql{hicommu}
	H_1^{[2]}(v)H_2^{[1]}(u)
	=
	H_2^{[1]}(u)H_1^{[2]}(v).
	\eeq
	Now multiply both sides of \eqref{disp} from the left by
	$H_1^{[1]}(u)^{-1}$ and from the right by
	$H_1^{[2]}(v)^{-1}$.
	Using the relations \eqref{honef} and \eqref{hicommu}, we obtain
	\ben
	\begin{aligned}
		E_{12}^{[1]}(u)F_{21}^{[2]}(v)&=
		H_1^{[1]}(u)^{-1}
		\bigl(S_1^{12}(u,v)-qI\bigr)H_2^{[1]}(u)-
		H_2^{[2]}(v)\bigl(S_1^{12}(u,v)-qI\bigr)
		H_1^{[2]}(v)^{-1}\\[0.4em]
		{}&+
		F_{21}^{[2]}(v)H_1^{[2]}(v)
		\Bigl(
		S_1^{12}(u,v)E_{12}^{[1]}(u)
		-E_{12}^{[2]}(v)\bigl(S_1^{12}(u,v)-qI\bigr)
		\Bigr)H_1^{[2]}(v)^{-1}.
	\end{aligned}
	\een
On the other hand, the $e_{12}\otimes e_{11}$ coefficient of the RTT
	relation is given by
	\begin{multline}
		H_1^{[1]}(u)E_{12}^{[1]}(u)H_1^{[2]}(v)+
		H_1^{[1]}(u)H_1^{[2]}(v)E_{12}^{[2]}(v)
		\bigl(S_1^{12}(u,v)-qI\bigr)\\[0.4em]
		{}=
		S_1^{12}(u,v)H_1^{[2]}(v)H_1^{[1]}(u)
		E_{12}^{[1]}(u)=
		H_1^{[1]}(u)H_1^{[2]}(v)S_1^{12}(u,v)
		E_{12}^{[1]}(u),
\non
	\end{multline}
	where in the last equality we used the rank-one RTT relation.
	Cancelling $H_1^{[1]}(u)$ on the left and rearranging gives
	\ben
H_1^{[2]}(v)
		\Bigl(
		S_1^{12}(u,v)E_{12}^{[1]}(u)
		-E_{12}^{[2]}(v)\bigl(S_1^{12}(u,v)-qI\bigr)
		\Bigr)
=E_{12}^{[1]}(u)H_1^{[2]}(v).
	\een
Hence, the last term in the above formula for
	$E_{12}^{[1]}(u)F_{21}^{[2]}(v)$ coincides with
	$F_{21}^{[2]}(v)E_{12}^{[1]}(u)$.
Finally, by moving it to the left we arrive at the desired exchange relation
	\begin{equation}\label{eq:rank-two-EF-exchange}
		\begin{aligned}
			\bigl[E_{12}^{[1]}(u),F_{21}^{[2]}(v)\bigr]
			{}&=
			H_1^{[1]}(u)^{-1}
			\bigl(S_1^{12}(u,v)-qI\bigr)H_2^{[1]}(u)\\[0.4em]
			{}&-
			H_2^{[2]}(v)\bigl(S_1^{12}(u,v)-qI\bigr)
			H_1^{[2]}(v)^{-1}.
		\end{aligned}
	\end{equation}
	
We will now aim to verify the relation
\eqref{eq:rank-two-FHE}.
The rank-one RTT relation gives
\ben
H_1^{[1]}(u)S_1^{21}(v,u)H_1^{[2]}(v)^{-1}
=
H_1^{[2]}(v)^{-1}S_1^{21}(v,u)H_1^{[1]}(u).
\een
	Substitute
	\ben
	S_1^{21}(v,u)
	=
	q^{-1}I-\bigl(S_1^{12}(u,v)-qI\bigr),
	\een
	then apply $\st_2$, and multiply from the left by $Q$ to get
	\beq\label{eq:QHS}
	\begin{aligned}
		&QH_1^{[1]}(u)
		\bigl(H_1^{[2]}(v)^{-1}\bigr)^{\st_2}
		\bigl(S_1^{12}(u,v)-qI\bigr)^{\st_2}\\[0.4em]
		&\qquad\qquad\qquad\qquad=
		q^{-1}Q
		\Bigl(
		H_1^{[1]}(u)
		\bigl(H_1^{[2]}(v)^{-1}\bigr)^{\st_2}
		-
		\bigl(H_1^{[2]}(v)^{-1}\bigr)^{\st_2}
		H_1^{[1]}(u)
		\Bigr),
	\end{aligned}
	\eeq
	by the second identity of \eqref{eq:rank-one-contractions}.
	By Lemma~\ref{lem:schur-rtt}, the entries of
	$H_2(v)$ supercommute with those of $H_1(v)^{-1}$.
	Therefore,
\ben
\Bigl(
		H_2^{[2]}(v)\bigl(S_1^{12}(u,v)-qI\bigr)
		H_1^{[2]}(v)^{-1}
		\Bigr)^{\st_2}=
		\bigl(H_1^{[2]}(v)^{-1}\bigr)^{\st_2}
		\bigl(S_1^{12}(u,v)-qI\bigr)^{\st_2}
		\bigl(H_2^{[2]}(v)\bigr)^{\st_2}.
	\een
	Applying the super-transposition $\st_2$ to both sides of
\eqref{eq:rank-two-EF-exchange}
	and multiplying from the left by $QH_1^{[1]}(u)$, we deduce
	from equation \eqref{eq:QHS} and the second identity of \eqref{eq:rank-one-contractions} that
	\beq\label{eq:QEF}
	\begin{aligned}
		&QH_1^{[1]}(u)
		\Bigl[
		E_{12}^{[1]}(u),
		\bigl(F_{21}^{[2]}(v)\bigr)^{\st_2}
		\Bigr]\\
		&\quad=
		-QH_1^{[1]}(u)
		\bigl(H_1^{[2]}(v)^{-1}\bigr)^{\st_2}
		\bigl(S_1^{12}(u,v)-qI\bigr)^{\st_2}
		\bigl(H_2^{[2]}(v)\bigr)^{\st_2}\\
		&\quad=
		-q^{-1}Q
		\Bigl(
		H_1^{[1]}(u)
		\bigl(H_1^{[2]}(v)^{-1}\bigr)^{\st_2}
		-
		\bigl(H_1^{[2]}(v)^{-1}\bigr)^{\st_2}
		H_1^{[1]}(u)
		\Bigr)
		\bigl(H_2^{[2]}(v)\bigr)^{\st_2}.
	\end{aligned}
	\eeq
By the last identity of \eqref{eq:rank-one-contractions} and Lemma \ref{lem:schur-rtt}, we have
	\ben
		QH_1^{[1]}(u)
		\bigl(H_1^{[2]}(u)^{-1}\bigr)^{\st_2}=
		Q\Bigl(
		H_1(u)^{\st}\bigl(H_1(u)^{-1}\bigr)^{\st}
		\Bigr)^{[2]}=z_{H_1}(u)Q
\een
and
\ben
		Q\bigl(H_1^{[2]}(u)^{-1}\bigr)^{\st_2}
		H_1^{[1]}(u)
		=
		Q\bigl(H_1(u)^{-1}H_1(u)\bigr)^{[1]}=Q.
	\een
Setting $v=u$ in the equation \eqref{eq:QEF} and using the
last identity in \eqref{eq:rank-one-contractions}, we obtain
	\begin{equation}\label{eq:contracted-correction}
			-qQH_1^{[1]}(u)
			\Bigl[
			E_{12}^{[1]}(u),
			\bigl(F_{21}^{[2]}(u)\bigr)^{\st_2}
			\Bigr]=
			\bigl(z_{H_1}(u)-1\bigr)QH_2^{[1]}(u).
	\end{equation}
Finally, using \eqref{eq:rank-one-contractions} and \eqref{eq:QFH}, we obtain
	\ben
	\begin{aligned}
		&Q\Bigl(
		(F_{21}(u)H_1(u)E_{12}(u))^{\st}
		-q(H_1(u)E_{12}(u))^{\st}F_{21}(u)^{\st}
		\Bigr)^{[2]}\\
		&\quad=
		QF_{21}^{[1]}(u)H_1^{[1]}(u)E_{12}^{[1]}(u)
		-qQH_1^{[1]}(u)E_{12}^{[1]}(u)
		\bigl(F_{21}^{[2]}(u)\bigr)^{\st_2}\\
		&\quad=
		-qQH_1^{[1]}(u)
		\Bigl[E_{12}^{[1]}(u),\bigl(F_{21}^{[2]}(u)\bigr)^{\st_2}\Bigr]=
		(z_{H_1}(u)-1)Q(H_2(u)^{\st})^{[2]},
	\end{aligned}
	\een
which yields
	\eqref{eq:rank-two-FHE}.
	
It remains to verify the factorization formula \eqref{factorz}.
	The constant terms of $H_i(u)^{\st}$ are triangular with
	invertible diagonal entries, so these matrix series are
	invertible.
	By \eqref{eq:rank-two-FH} and \eqref{eq:rank-two-FHE},
	the Schur complement of $H_1(u)^{\st}$ in $L(u)^{\st}$ is
	\ben
	\begin{aligned}
		(H_2(u)+F_{21}(u)H_1(u)E_{12}(u))^{\st}
		{}&-(H_1(u)E_{12}(u))^{\st}(H_1(u)^{\st})^{-1}
		(F_{21}(u)H_1(u))^{\st}\\[0.4em]
		{}=
		H_2(u)^{\st}&+(F_{21}(u)H_1(u)E_{12}(u))^{\st}
		-q(H_1(u)E_{12}(u))^{\st}F_{21}(u)^{\st}
	\end{aligned}
	\een
which coincides with $z_{H_1}(u)H_2(u)^{\st}$.
	Since $z_{H_1}(u)=1+O(u^{-1})$, this Schur complement is
	invertible. The block formula for matrix inverses therefore gives
	\beql{firsteq}
	\bigl((L(u)^{\st})^{-1}\bigr)_{22}
	=
	(z_{H_1}(u)H_2(u)^{\st})^{-1}.
	\eeq
	On the other hand,
	\ben
	L(u)^{\st}D(L(u)^{-1})^{\st}=z(u)D
	\qquad\text{with}\qquad
	D=\operatorname{diag}\ts(q^{-2}I_2,q^{-4}I_2),
	\een
which implies
	\ben
	(L(u)^{\st})^{-1}
	=
	z(u)^{-1}D(L(u)^{-1})^{\st}D^{-1}.
	\een
By taking the $(2,2)$-block, we get
\beql{secondeq}
	\bigl((L(u)^{\st})^{-1}\bigr)_{22}
	=
	z(u)^{-1}(H_2(u)^{-1})^{\st},
	\eeq
because
\ben
(L(u)^{-1})_{22}=H_2(u)^{-1}.
\een
By equating the right hand sides of \eqref{firsteq} and \eqref{secondeq}
and multiplying from the
	left by the matrix $z_{H_1}(u)H_2(u)^{\st}$ we derive
	\ben
	I_2
	=
	z(u)^{-1}z_{H_1}(u)H_2(u)^{\st}(H_2(u)^{-1})^{\st}
	=
	z(u)^{-1}z_{H_1}(u)z_{H_2}(u)I_2.
	\een
	Thus, the factorization formula \eqref{factorz} follows,
completing the proof of the lemma.
\end{proof}

We now return to the general values of $n$. For $i,j\in\{2,\ldots,n\}$
write
\ben
L_{\mathcal J_1,\mathcal J_j}(u)=H_1(u)E_{1j}(u),
\qquad
L_{\mathcal J_i,\mathcal J_1}(u)=F_{i1}(u)H_1(u).
\een
The $(i,j)$-block of the Schur complement $T(u)$ can then be written as
\ben
T_{ij}(u)
=
L_{\mathcal J_i,\mathcal J_j}(u)
-
F_{i1}(u)H_1(u)E_{1j}(u).
\een

By taking the $(1,i)$-row blocks and $(1,j)$-column blocks
in the RTT relation, we get the
RTT relation for the matrix
\ben
\begin{pmatrix}
	H_1(u)&H_1(u)E_{1j}(u)\\
	F_{i1}(u)H_1(u)&
	T_{ij}(u)+F_{i1}(u)H_1(u)E_{1j}(u)
\end{pmatrix}.
\een
By Lemma~\ref{lem:schur-rtt}, the coefficients of
$H_1(u)$ supercommute with those of $T_{ij}(v)$.
Note that in the above derivations of
\eqref{eq:rank-two-FH} and \eqref{eq:rank-two-FHE} we did not use
the inverse of the second Schur block, and hence the same arguments
apply with $F_{21}(u),E_{12}(u)$ and $H_2(u)$ respectively replaced by
$F_{i1}(u),E_{1j}(u)$ and $T_{ij}(u)$. Therefore, we get the relations
\begin{equation}\label{eq:general-FH}
	\bigl(F_{i1}(u)H_1(u)\bigr)^{\st}
	=
	qH_1(u)^{\st}F_{i1}(u)^{\st},
\end{equation}
and
\begin{equation}\label{eq:general-FHE}
\bigl(F_{i1}(u)H_1(u)E_{1j}(u)\bigr)^{\st}
		-q\bigl(H_1(u)E_{1j}(u)\bigr)^{\st}F_{i1}(u)^{\st}
		=
		\bigl(z_{H_1}(u)-1\bigr)T_{ij}(u)^{\st}.
\end{equation}

We are now in a position to derive the product formula for the series $z(u)$
defined by \eqref{eq:central}. Recall the Schur complements
defined in \eqref{eq:paired-schur}.

\bpr\label{prop:crossing-factorization}
We have the factorization formula
	\begin{equation}\label{eq:crossing-factorization}
			z(u)=\prod_{i=1}^{n}z_{H_i}(u).
	\end{equation}
\epr

\begin{proof}
	We argue by induction on $n$, following the
	rank-reduction method of
	\cite[Theorem~8.6]{cw:dp}.
	The base case $n=1$ has been taken care of in \eqref{eq:schur-crossing}.
Suppose that $n\geqslant 2$ and 	
consider the homomorphism
\ben
\psi_1:\U_q(\wh\q_{n-1})\to \U_q(\wh\q_n)
\een
taking the generator matrix for $\U_q(\wh\q_{n-1})$ to the
Schur complement $T(u)$.
We start by proving that
\begin{equation}\label{eq:crossing-rank-recursion}
	z(u)=z_{H_1}(u)\,\psi_1(z_{n-1}(u)),
\end{equation}
where $z_{n-1}(u)$ is the series $z(u)$ associated with $\U_q(\wh\q_{n-1})$.
	The block inverse formula gives
	\ben
	(L(u)^{-1})_{ni}=(T(u)^{-1})_{ni}\quad(i\ge2),
	\qquad
	(L(u)^{-1})_{n1}
	=-\sum_{i=2}^{n}(T(u)^{-1})_{ni}F_{i1}(u).
	\een
By taking the $(1,n)$-block in \eqref{eq:central} and using
	\eqref{eq:general-FH} we derive
	\ben
	\sum_{i=2}^{n}
	\bigl((T(u)^{-1})_{ni}F_{i1}(u)\bigr)^{\st}
	=
	q\sum_{i=2}^{n}q^{-2(i-1)}
	F_{i1}(u)^{\st}(T(u)^{-1})_{ni}^{\st}.
	\een
Now take the $(n,n)$-block in \eqref{eq:central} and substitute this expression.
Applying
	\eqref{eq:general-FHE} with $j=n$, we obtain that $z(u)I_2$ equals
	\ben
	\begin{aligned}
		\sum_{i=2}^{n}q^{2(n-i)}
		\Bigl[
		T_{in}(u)^{\st}
		{}&+(F_{i1}(u)H_1(u)E_{1n}(u))^{\st}
		-q(H_1(u)E_{1n}(u))^{\st}F_{i1}(u)^{\st}
		\Bigr](T(u)^{-1})_{ni}^{\st}\\
		&=
		z_{H_1}(u)\sum_{i=2}^{n}q^{2(n-i)}
		T_{in}(u)^{\st}(T(u)^{-1})_{ni}^{\st}=
		z_{H_1}(u)\,\psi_1(z_{n-1}(u))I_2,
	\end{aligned}
	\een
thus proving \eqref{eq:crossing-rank-recursion}.
	
	By the associativity of Schur complementation, the
	successive diagonal Gauss blocks of $T(u)$ are
	$H_2(u),\ldots,H_n(u)$. Hence the induction hypothesis
	gives
	\ben
	\psi_1\bigl(z_{n-1}(u)\bigr)
	=\prod_{i=2}^{n}z_{H_i}(u),
	\een
	and the proof is completed by the application of \eqref{eq:crossing-rank-recursion}.
\end{proof}

\subsection{The Berezinian formula}

The factorization of $z(u)$ in Proposition~\ref{prop:crossing-factorization} reduces
the problem of finding an explicit Berezinian formula to the case $n=1$.
With $u=\phi(v)$ as in \eqref{eq:phi}, set
\begin{equation}\label{eq:xi-berezinian}
	\xi(v)=\frac{2u-(q^2+1)v}{(q^2-1)v\tss u^2}.
\end{equation}
The desired Berezinian formula for $n=1$ is given by the following lemma.

\ble
\label{lem:rank-one-berezinian}
For $n=1$, the series $b(v)$ of Theorem~\ref{thm:liouville}
is given by
\begin{equation}\label{eq:rank-one-berezinian}
		b(v)=K^2\Bigl(L_{1,1}(u)\bigl(L(u)^{-1}\bigr)_{-1,-1}+\xi(v)L_{-1,1}(u)
		\bigl(L(u)^{-1}\bigr)_{-1,1}
		\Bigr)^{-1},
\end{equation}
where $u=\phi(v)$ and $K=L_{1,1}^{(0)}$.
\ele

\begin{proof}
	Set $w=\phi(q^2v)$ and $Y(u)=L(u)^{-1}$.
	
	\smallskip
	\noindent\emph{Step 1: Reduction to a shift relation.}
	By Theorem~\ref{thm:liouville}, the central series
\ben
b(v)\in 1+v^{-1}U_q(\hat{\mathfrak{q}}_1)[[v^{-1}]]
\een
is uniquely characterized by the $q^2$-difference equation
	\ben
	b(q^2v)=z(u)\,b(v)
	\quad\Longleftrightarrow\quad
	b(v)^{-1}=z(u)\,b(q^2v)^{-1}.
	\een
	Finding an explicit formula for $b(v)^{-1}$ (up to an invertible central constant) therefore amounts to expressing $z(u)$ through a relation that separates the spectral parameter $u=\phi(v)$ from its shifted counterpart $w=\phi(q^2v)$. In $U_q(\hat{\mathfrak{q}}_1)$, the series $z(u)$ is governed by the crossing relation $L(u)^{\st}Y(u)^{\st}=z(u)I_2$, whose first column reads
	\begin{equation}\label{eq:crossing-col}
		\binom{L_{-1,-1}(u)}{L_{-1,1}(u)}Y_{-1,-1}(u)
		+\binom{-L_{1,-1}(u)}{L_{1,1}(u)}Y_{-1,1}(u)
		=\binom{z(u)}{0}.
	\end{equation}

	\smallskip
	\noindent\emph{Step 2: Separation of variables via fusion.}
	The equation \eqref{eq:phi} implies that
	\begin{equation}\label{eq:rank-one-fusion}
		(u-w)^2(uw-1)^2
		=(q-q^{-1})^2uw\bigl((uw-1)^2+(u-w)^2\bigr).
	\end{equation}
	By the relations \eqref{rem:phi-origin} and \eqref{eq:rank-one-fusion}, we have $S_1^{12}(u,w)S_1^{21}(w,u)=0$. Therefore, we have
	\begin{equation}\label{eq:rank-one-fused-rtt}
		S_1^{12}(u,w)L^{[2]}(w)L^{[1]}(u)S_1^{21}(w,u)=0.
	\end{equation}
	In the ordered basis $\{e_{-1}\otimes e_1, e_1\otimes e_{-1}, e_{-1}\otimes e_{-1}, e_1\otimes e_1\}$ of $\mathbb{C}^{1|1}\otimes\mathbb{C}^{1|1}$, the even operator $S_1^{12}(u,w)$ is block diagonal, with the odd and even $2\times 2$ blocks of the form
	\ben
	M_{\mathrm{odd}}(u,w)=
	\begin{pmatrix}
		q+\dfrac{\ep}{uw-1} & \dfrac{\ep u}{w-u}\\[8pt]
		\dfrac{\ep w}{w-u} & q^{-1}-\dfrac{\ep}{uw-1}
	\end{pmatrix}
\een
and
\ben
	M_{\mathrm{even}}(u,w)=
	\begin{pmatrix}
		q^{-1}-\dfrac{\ep u}{w-u} & -\dfrac{\ep uw}{uw-1}\\[8pt]
		-\dfrac{\ep}{uw-1} & q+\dfrac{\ep u}{w-u}
	\end{pmatrix}.
	\een
	By \eqref{eq:rank-one-fusion}, both blocks have vanishing determinant and therefore
are of rank $1$. Setting
	\ben
	h=\frac{(q^2-1)u(uw-1)}{(q^2uw-1)(w-u)},
	\qquad
	\eta=-\frac{(q^2-1)(w-u)}{(uw-1)(q^2w-u)},
	\een
	the row spaces of $M_{\mathrm{odd}}(u,w)$ and $M_{\mathrm{even}}(u,w)$ are spanned by $r_{\mathrm{odd}}=(1,\; h)$ and $r_{\mathrm{even}}=(\eta,\; 1)$, respectively, while $\ker M_{\mathrm{odd}}(u,w)=\mathbb{C}\,c_{\mathrm{odd}}$ with $c_{\mathrm{odd}}=\binom{-h}{1}$. Since $S_1^{21}(w,u)=P S_1^{12}(w,u)P$ is nonzero on the odd subspace and $S_1^{12}(u,w)S_1^{21}(w,u)=0$, its odd column space coincides with $\ker M_{\mathrm{odd}}(u,w)=\mathbb{C}\,c_{\mathrm{odd}}$.  Evaluating \eqref{eq:rank-one-fused-rtt} on the odd subspace therefore yields the two pairings
	\begin{align*}
		(1,\; h)
		\begin{pmatrix}
			L_{1,1}(w)L_{-1,-1}(u) & -L_{1,-1}(w)L_{-1,1}(u)\\
			L_{-1,1}(w)L_{1,-1}(u) &  L_{-1,-1}(w)L_{1,1}(u)
		\end{pmatrix}
		\binom{-h}{1} &= 0
\end{align*}
and
	\begin{align*}	(\eta,\; 1)
		\begin{pmatrix}
			-L_{-1,1}(w)L_{-1,-1}(u) &  L_{-1,-1}(w)L_{-1,1}(u)\\
			-L_{1,1}(w)L_{1,-1}(u)   & -L_{1,-1}(w)L_{1,1}(u)
		\end{pmatrix}
		\binom{-h}{1} &= 0.
	\end{align*}
	Grouping the terms according to the two rows of $L(u)$ appearing in \eqref{eq:crossing-col}, we obtain
	\ben
		L_{1,1}(w)L_{-1,-1}(u)+h^{-1}L_{1,-1}(w)L_{-1,1}(u)
		=L_{-1,-1}(w)L_{1,1}(u)-hL_{-1,1}(w)L_{1,-1}(u)
\een
and
\ben
		h\eta L_{-1,1}(w)L_{-1,-1}(u)+\eta L_{-1,-1}(w)L_{-1,1}(u)
		=L_{1,-1}(w)L_{1,1}(u)-hL_{1,1}(w)L_{1,-1}(u).
\een
These relations can be written in the combined
matrix form as
	\begin{equation}\label{eq:rank-one-col-first}
		M(w)\binom{L_{-1,-1}(u)}{L_{-1,1}(u)}
		=L(w)\binom{L_{1,1}(u)}{-hL_{1,-1}(u)},
	\end{equation}
	where
	\ben
	M(w)=
	\begin{pmatrix}
		L_{1,1}(w)        & h^{-1}L_{1,-1}(w)\\
		h\eta L_{-1,1}(w) & \eta L_{-1,-1}(w)
	\end{pmatrix}.
	\een
	Observe that $M(w)$ is obtained from $L(w)$ by
	\ben
	M(w)=D_1L(w)D_2,
	\qquad
	D_1=\begin{pmatrix} 0 & 1\\ h\eta & 0 \end{pmatrix},
	\qquad
	D_2=\begin{pmatrix} 0 & h^{-1}\\ 1 & 0 \end{pmatrix},
	\een
	with $D_1^2=h\eta I_2$. Multiplying \eqref{eq:rank-one-col-first} from the left by $h^{-1}D_1$ swaps $M(w)$ and $L(w)$, yielding
	\begin{equation}\label{eq:rank-one-col-second}
		M(w)\binom{-L_{1,-1}(u)}{L_{1,1}(u)}
		=L(w)\binom{h^{-1}\eta L_{-1,1}(u)}{\eta L_{-1,-1}(u)}.
	\end{equation}
	Now multiply \eqref{eq:rank-one-col-first}
from the right by $Y_{-1,-1}(u)$, then multiply
\eqref{eq:rank-one-col-second} from the right by $Y_{-1,1}(u)$ and add the
 resulting expressions. By \eqref{eq:crossing-col}, the sum simplifies to
	\ben
	M(w)\binom{z(u)}{0}
	=L(w)\binom{L_{1,1}(u)Y_{-1,-1}(u)+h^{-1}\eta L_{-1,1}(u)Y_{-1,1}(u)}{-hL_{1,-1}(u)Y_{-1,-1}(u)+\eta L_{-1,-1}(u)Y_{-1,1}(u)}.
	\een
	Multiplying from the left by $Y(w)$, taking the top entry, and using the centrality of $z(u)$ separates $u$ and $w$:
	\begin{multline}\label{eq:rank-one-contracted}
		L_{1,1}(u)Y_{-1,-1}(u)+h^{-1}\eta L_{-1,1}(u)Y_{-1,1}(u)\\[0.3em]
		{}=z(u)\Bigl(Y_{-1,-1}(w)L_{1,1}(w)+h\eta Y_{-1,1}(w)L_{-1,1}(w)\Bigr).
	\end{multline}
	
	\smallskip
	\noindent\emph{Step 3: Shift relation and uniqueness.}
	Eliminating $v$ via \eqref{eq:phi} and using \eqref{eq:rank-one-fusion}, a direct calculation from \eqref{eq:xi-berezinian} shows that
	\begin{equation}\label{eq:xiscalar}
		h^{-1}\eta=\xi(v),
		\qquad
		h\eta=\xi(q^2v).
	\end{equation}
	Accordingly, setting
	\ben
	F(v)=L_{1,1}(u)Y_{-1,-1}(u)+\xi(v)L_{-1,1}(u)Y_{-1,1}(u),
	\een
we can write
\eqref{eq:rank-one-contracted} as
	\begin{equation}\label{eq:rank-one-reversed-expression}
		F(v)=z(u)\Bigl(
		Y_{-1,-1}(w)L_{1,1}(w)
		+\xi(q^2v)Y_{-1,1}(w)L_{-1,1}(w)
		\Bigr).
	\end{equation}
Take the $(1,-1)$-entry of $L(w)^{\st}Y(w)^{\st}=z(w)I_2$ and the $(-1,1)$-entry of $Y(w)L(w)=I_2$ to get
	\ben
	L_{1,1}(w)Y_{-1,1}(w)=-L_{-1,1}(w)Y_{-1,-1}(w),
	\qquad
	Y_{-1,-1}(w)L_{-1,1}(w)=-Y_{-1,1}(w)L_{1,1}(w),
	\een
	and hence
	\ben
	L_{1,1}(w)Y_{-1,1}(w)L_{-1,1}(w)
	=-L_{-1,1}(w)Y_{-1,-1}(w)L_{-1,1}(w)
	=L_{-1,1}(w)Y_{-1,1}(w)L_{1,1}(w).
	\een
	Therefore, multiplying \eqref{eq:rank-one-reversed-expression} from the left by $L_{1,1}(w)$ and using $w=\phi(q^2v)$, we have
	\begin{equation}\label{eq:rank-one-conjugation}
		\begin{aligned}
			L_{1,1}(w)F(v)
			&=z(u)\Bigl(
			L_{1,1}(w)Y_{-1,-1}(w)
			+\xi(q^2v)L_{-1,1}(w)Y_{-1,1}(w)
			\Bigr)L_{1,1}(w)\\
			&=z(u)F(q^2v)L_{1,1}(w).
		\end{aligned}
	\end{equation}
	
	Finally, since
\ben
u=\frac{2q^2}{q^2+1}v+O(v^{-1}),
\een
we have $u^{-1}=O(v^{-1})$ and $\xi(v)=O(v^{-2})$ by \eqref{eq:xi-berezinian}. Together with the upper triangularity of $L^{(0)}$ (which gives $L_{-1,-1}^{(0)}=K^{-1}$ and hence $Y_{-1,-1}^{(0)}=K$), this implies $F(v)=K^2+O(v^{-1})$, so that
$F(v)$ is invertible and
\ben
b(v)F(v)=K^2+O(v^{-1}).
\een
Since $b(v)$ is central and $b(q^2v)=z(u)b(v)$, multiplying \eqref{eq:rank-one-conjugation} by $b(v)$ gives
	\ben
	L_{1,1}(w)b(v)F(v)
	=b(q^2v)F(q^2v)L_{1,1}(w).
	\een
	Taking the $u\to\infty$ limit in the rank-one RTT relation shows that $K$ is central and invertible in $U_q(\hat{\mathfrak{q}}_1)$. If $b(v)F(v)-K^2$ had first nonzero term $X_m v^{-m}$ with $m\ge 1$, then comparing the coefficients of $v^{-m}$ using $L_{1,1}(w)=K+O(v^{-1})$ would yield
	\ben
	KX_m=q^{-2m}X_mK=q^{-2m}KX_m.
	\een
	As $K$ is invertible and $q$ is not a root of unity, this forces $X_m=0$. Thus $b(v)F(v)=K^2$, and consequently $b(v)=K^2F(v)^{-1}$.
\end{proof}

We now return to arbitrary values of $n$.
By Lemma~\ref{lem:schur-rtt}, each Schur block $H_i(u)$
satisfies the rank-one RTT relation and the required
constant-term conditions.
After relabelling $(-1,1)$ as $(-i,i)$, the substitution
\[
L(u)\longmapsto H_i(u),
\qquad K\longmapsto K_i
\]
defines an algebra homomorphism and sends $z(u)$ to
$z_{H_i}(u)$.
We may therefore apply
Lemma~\ref{lem:rank-one-berezinian} to each block.

The following theorem provides an explicit formula for the
quantum queer Berezinian. As before, we use the relation $u=\phi(v)$; see
\eqref{eq:phi}.

\bth
	\label{thm:explicit-berezinian}
	The series $b(v)$ of Theorem \ref{thm:liouville} is given by
	\beql{eq:explicit-berezinian}
			b(v)=\prod_{i=1}^n K_i^2\Bigl(
			\bigl(H_i(u)\bigr)_{22}
			\bigl(H_i(u)^{-1}\bigr)_{11}+\xi(v)\bigl(H_i(u)\bigr)_{12}
			\bigl(H_i(u)^{-1}\bigr)_{12}
			\Bigr)^{-1},
		\eeq
where the subscripts $1,2$ refer to the ordered positions
	$-i,i$ in $H_i(u)$, and the product is taken in
	increasing order of $i$.
\eth

\begin{proof}
	By Lemma~\ref{lem:rank-one-berezinian}, each factor on
	the right-hand side of \eqref{eq:explicit-berezinian}
	has constant term $1$.
	Its value at $q^2v$ is its value at $v$ multiplied by
	$z_{H_i}(\phi(v))$.
	By Lemma~\ref{lem:schur-rtt}, the coefficient algebras
	of distinct Schur blocks supercommute.
	All the displayed factors and crossing series are even.
	We may therefore multiply their rank-one Liouville
	identities and use Proposition \ref{prop:crossing-factorization}:
	\ben
	\prod_{i=1}^n z_{H_i}(\phi(v))=z(\phi(v)).
	\een
	It follows that the right-hand side of
	\eqref{eq:explicit-berezinian} is a normalized solution
	of
	\ben
	b(q^2v)=z(\phi(v))b(v).
	\een
	Uniqueness in Theorem \ref{thm:liouville} identifies it with $b(v)$.
\end{proof}

\begin{remark}
To compare the series $b(v)$ with its counterpart for the quantum affine algebra
$\U_q(\wh\gl_n)$ in \cite{br:nb} and \cite{jlm:eq}, note that the corresponding quantum
Liouville formula reads
\ben
z^\pm(v)
=
\frac{\operatorname{qdet}L^\pm(vq^2)}
{\operatorname{qdet}L^\pm(v)}.
\een
In the quantum queer settings, the change of parameter
$u=\phi(v)$ gives the analogous identity
\ben
z(\phi(v))=\frac{b(q^2v)}{b(v)}.
\een
Therefore, $b(v)$ plays the role of the quantum
determinant in the Liouville formula.
	
	Moreover, the evaluated central character is also compatible
	with the Berezinian normalization:
	\ben
	\chi_\lambda\bigl(\ev(b(v))\bigr)
	=
	\prod_{i=1}^n
	\frac{1-\kappa_i^2v^{-1}}
	{1-\kappa_i^{-2}v^{-1}}.
	\een
	This is the ordinary Berezinian of the diagonal
	supermatrix
	\ben
	\operatorname{diag}
	\bigl(
	1-\kappa_1^2v^{-1},\ldots,1-\kappa_n^2v^{-1}
	\mid
	1-\kappa_1^{-2}v^{-1},\ldots,1-\kappa_n^{-2}v^{-1}
	\bigr).
	\een

\end{remark}

\section{Quantum Berezinian for the queer Yangian}
\label{sec:yang}

Here we give a Yangian version of Theorem~\ref{thm:explicit-berezinian}
providing a similar formula for the queer quantum Berezinian.
Throughout this section,
$u$ denotes the additive spectral parameter, and $Z(u)$ denotes the central series introduced
by Nazarov \cite[Section~3]{n:yq} and we use his notation for the generators
of the Yangian $\Y(\q_n)$.
For the generator matrix $T(u)$ for $\Y(\q_1)$, set
\[
C(u)=T_{11}(u)\bigl(T(-u)^{-1}\bigr)_{11},
\qquad
D(u)=T_{1,-1}(u)\bigl(T(u)^{-1}\bigr)_{1,-1}.
\]
These series have even central coefficients and satisfy the relations
\begin{equation}\label{eq:Nazarov-CD}
	D(-u)=D(u),\qquad
	C(u)-C(-u)=4u\tss D(u),
\end{equation}
with $C(u)=1+O(u^{-1})$ and $D(u)=O(u^{-2})$; see
\cite[Sections~VII--VIII]{n:qb}.

We will also rely on the work of Chang and Wang~\cite{cw:dp}, where
the block Gauss decomposition of the Yangian generator matrix $T(u)$
was given. As in Section~\ref{subsec:bgd}, the Yangian generator series are
re-arranged into $2\times 2$ blocks.
We let $C_i(u)$ and $D_i(u)$ denote the respective images
of the series $C(u)$ and $D(u)$
in the $i$-th
block of the Gauss decomposition. We have the
factorization formula
\begin{equation}\label{eq:CW-factorization}
	Z(u)=\prod_{i=1}^n
	\bigl(C_i(u)C_i(-u)-D_i(u)D_i(-u)\bigr),
\end{equation}
where the different block subalgebras supercommute; see
\cite[Theorem~4.1, Lemma~4.2, and Theorem~8.6]{cw:dp}.
The formula \eqref{eq:CW-factorization} can be regarded as a rational counterpart
of the
factorization formula of Proposition~\ref{prop:crossing-factorization}.

To state our formula for the quantum Berezinian, set
\begin{equation}\label{eq:yangian-sigma}
		\sigma(x)=\sqrt{x(x+1)}
		=x+\frac12+O(x^{-1}),
	\end{equation}
	where the square root is expanded at infinity.

\bth\label{thm:yangian-branch}
	 The formula
	\begin{equation}\label{eq:yangian-branch}
		\mathcal B_n(x)=
		\prod_{i=1}^n
		\bigl[
		C_i(u)-(2u+2x+1)D_i(u)
		\bigr]^{-1},
		\qquad u=\sigma(x),
	\end{equation}
defines a unique formal series in $x^{-1}$
with the constant term $1$ satisfying the relation
	\begin{equation}\label{eq:yangian-liouville}
		\mathcal B_n(x+1)
		=Z(\sigma(x))\ts \mathcal B_n(x).
	\end{equation}
The coefficients of $\mathcal B_n(x)$ are even and central in $\Y(\q_n)$,
	and, under the coproduct map we have
	\begin{equation}\label{eq:yangian-group-like}
		\Delta:\mathcal B_n(x)
\mapsto \mathcal B_n(x)\otimes\mathcal B_n(x).
	\end{equation}
\eth

\begin{proof}
First consider the case $n=1$. By the results of \cite{n:qb},
	\ben
	\begin{aligned}
		\Delta C(u)
		&=C(u)\otimes C(u)+D(u)\otimes D(u),\\[0.4em]
		\Delta D(u)
		&=C(u)\otimes D(u)+D(u)\otimes C(u)
		-4uD(u)\otimes D(u).
	\end{aligned}
	\een
	Since
	\ben
	(2u+2x+1)^2-4u(2u+2x+1)
	=(2x+1)^2-4u^2=1,
	\een
	we obtain
	\begin{multline}
		\Delta\bigl(\mathcal B_1(x)^{-1}\bigr)
		=C(u)\otimes C(u)
		-(2u+2x+1)
		\bigl(C(u)\otimes D(u)+D(u)\otimes C(u)\bigr)\\[0.4em]
		{}+\bigl(1+4u(2u+2x+1)\bigr)D(u)\otimes D(u),
\non		
	\end{multline}
which coincides with $\mathcal B_1(x)^{-1}\otimes\mathcal B_1(x)^{-1}$.
Since $C(u)=1+O(u^{-1})$ and $D(u)=O(u^{-2})$, we have
	$\mathcal B_1(x)^{-1}=1+O(x^{-1})$.
	Taking the inverses proves \eqref{eq:yangian-group-like} for $n=1$.

To prove the relation \eqref{eq:yangian-liouville} for $n=1$ we use the same
argument as in \cite[Section~VIII]{n:qb}, which reduces the verification
of the Yangian formulas to their images under the evaluation
homomorphism $\ev:\Y(\q_1)\to \U(\q_1)$.
Let $a$ denote the even Cartan generator of $\q_1$.
The images of the series are given by
\ben
	\ev: C(u)\mapsto\frac{(u-a)^2}{u^2-a^2-a},
	\qquad
	\ev: D(u)\mapsto -\frac{a}{u^2-a^2-a},
	\qquad
	\ev: Z(u)\mapsto \frac{u^2-a^2+a}{u^2-a^2-a}.
	\een
	Hence, the evaluation image of $\mathcal B_1(x)^{-1}$ is given by
	\ben
	\begin{aligned}
		\frac{(u-a)^2+(2u+2x+1)a}{u^2-a^2-a}&=\frac{x(x+1)+a^2+(2x+1)a}
		{x(x+1)-a^2-a}\\
		&=\frac{(x+a)(x+a+1)}{(x-a)(x+a+1)}
		=\frac{x+a}{x-a}
	\end{aligned}
	\een
so that
	\ben
	\ev:\mathcal B_1(x)\mapsto\frac{x-a}{x+a}.
	\een
This shows that the evaluation image of the ratio $\mathcal B_1(x+1)/\mathcal B_1(x)$
coincides with that of $Z(\sigma(x))$.
	
	To recover the identity in the Yangian, we use the composition of
homomorphisms
	\beql{compev}
	\ev^{\otimes m}\circ\Delta^{(m-1)}
	:
	\Y(\q_1)
	\longrightarrow \U(\q_1)^{\otimes m},
	\qquad m\ge1.
	\eeq
	We have showed that the series $\mathcal B_1(x)$ is group-like
and so is
$Z(u)$ by \cite[Eq.~(48)]{n:qb}. Hence,
for any $m\ge1$, the images of the series $\mathcal B_1(x+1)$
and $Z(\sigma(x))\mathcal B_1(x)$ under the map \eqref{compev} coincide.
As shown in \cite[Section~VIII]{n:qb},
	\ben
	\bigcap_{m\ge1}
	\ker\bigl(\ev^{\otimes m}\circ\Delta^{(m-1)}\bigr)
	=\{0\},
	\een
thus implying \eqref{eq:yangian-liouville} for $n=1$.
	
	For arbitrary $n\geqslant 2$, apply the rank-one identity to each
	diagonal Gauss block. The factors are even, and distinct
	block subalgebras supercommute.
The relation \eqref{eq:yangian-liouville} follows by multiplying these identities.
The remaining parts of the theorem are straightforward to verify.
\end{proof}

\begin{remark}
Similar to Remark~\ref{rem:classical-comparison}, we compare the quantum queer
superalgebra formulas with their Yangian counterparts.
Set $q=e^h$ and $v=e^{2h x}$.
	Then $q^2v=e^{2h(x+1)}$, so the multiplicative
	shift $v\mapsto q^2v$ becomes the additive shift
	$x\mapsto x+1$.
	The definition \eqref{eq:phi} of the series $\phi(v)$ gives
	\ben
	\frac{\phi(e^{2h x})+\phi(e^{2h x})^{-1}}{2}
	=
	\frac{\cosh((2x+1)h)}{\cosh h}
	=
	1+2h^2x(x+1)+O(h^4).
	\een
Recalling the expansion \eqref{eq:yangian-sigma}, we get
	\ben
	\phi(e^{2h x})
	=
	1+2h\tss \sigma(x)+O(h^2).
	\een
	
For $\kappa_i=e^{h\lambda_i}$, the evaluated central character \eqref{eq:z-character-phi} of the quantum loop series $b(v)$ at $v=e^{2h x}$ satisfies
\ben
\lim_{h\to 0}\chi_\lambda\bigl(\mathrm{ev}(b(e^{2h x}))\bigr)
=\lim_{h\to 0}\ts\prod_{i=1}^n
\frac{e^{2h x}-e^{2h\lambda_i}}
{e^{2h x}-e^{-2h\lambda_i}}
=\prod_{i=1}^n\frac{x-\lambda_i}{x+\lambda_i}.
\een
Denoting this rational function in $x$ by $A(x)$ we get
	\ben
	\frac{A(x+1)}{A(x)}=\prod_{i=1}^n
	\frac{x(x+1)-\lambda_i(\lambda_i-1)}
	{x(x+1)-\lambda_i(\lambda_i+1)},
	\een
which coincides with the function $Z_{\mathrm{cl}}(v)$ in
\eqref{eq:classical} for $v=\sigma(x)$.
\end{remark}

\begin{remark}\label{rem:yangian-berezinian-symbol}
	Equip $\Y(\q_1)$ with an ascending filtration by setting
	$\deg T_{ij}^{(r)}=r$. The group-like series $\mathcal B_1(x)$
	and Nazarov's quantum Berezinian $C(x)$ have the same image
	coefficientwise in the associated graded algebra. More precisely,
	if
	\ben
	\mathcal B_1(x)=1+\sum_{r\ge1}B_r x^{-r},
	\qquad
	C(x)=1+\sum_{r\ge1}C_r x^{-r},
	\een
	then $B_r-C_r\in F_{r-1}\Y(\q_1)$ for every $r\ge1$.
	
To see this, put $u=\sigma(x-1)$, so that
	$(2x-1)^2-4u^2=1$. By \eqref{eq:Nazarov-CD} and
	\cite[Eq.~(68)]{n:qb},
	\ben
	\begin{aligned}
		Z(u)
		&=C(u)C(-u)-D(u)^2\\
		&=\bigl[C(u)-(2u+2x-1)D(u)\bigr]
		\bigl[C(u)+(2x-1-2u)D(u)\bigr],
	\end{aligned}
	\een
where the first factor in the product coincides with $\mathcal B_1(x-1)^{-1}$.
	Since $\mathcal B_1(x)=Z(u)\ts\mathcal B_1(x-1)$ by
	\eqref{eq:yangian-liouville}, we obtain
	\ben
	\begin{aligned}
		\mathcal B_1(x)
		&=C(u)+(2x-1-2u)D(u)\\
		&=C(u)+\frac{2x-1-2u}{4u}\bigl(C(u)-C(-u)\bigr).
	\end{aligned}
	\een
	Now, $u=x-\tfrac12+O(x^{-1})$, so
	$u^{-s}=x^{-s}+O(x^{-s-1})$ for $s\ge1$, and
	$(2x-1-2u)/(4u)=O(x^{-2})$.
	Thus the coefficient of $x^{-r}$ in the last expression is $C_r$
	plus a linear combination of $C_s$ with $1\le s<r$.
	Since $C_s\in F_s\Y(\q_1)$, this proves the claim.
	In particular, the graded image of $\mathcal B_1(x)$ is the
	classical Berezinian of the rank-one RTT matrix~(63) in
	\cite[Section~VIII]{n:qb}, as it is for $C(x)$.
\end{remark}

\bre\label{rem:compare}
Poletaeva and Serganova constructed central elements $Z_{2r}^{\mathrm{PS}}$ of the Yangian $\Y(\q_1)$
in \cite[Lemma~5.1]{ps:rp}. Putting $u=\sigma(x)$ in the comparison formula of Chang and Hu
	\cite[Eqs.~(3.2) and~(3.12)]{ch:nc} to obtain
	\ben
	\mathcal B_1(x)^{-1}
	= C(u)-(2u+2x+1)D(u)
	= \frac{1+\displaystyle\sum_{r\geq0}Z_{2r}^{\mathrm{PS}}x^{-2r-1}}
	{1-\displaystyle\sum_{r\geq0}Z_{2r}^{\mathrm{PS}}x^{-2r-1}}.
	\een
	Equivalently,
	\ben
	\sum_{r\geq0}Z_{2r}^{\mathrm{PS}}x^{-2r-1}
	=\frac{1-\mathcal B_1(x)}{1+\mathcal B_1(x)}.
	\een
This connects the Poletaeva--Serganova central elements with the coefficients
of the queer quantum Berezinian.
\ere

\section*{Declarations}

\subsection*{Competing interests}
The authors have no competing interests to declare that are relevant to the content of this article.

\subsection*{Acknowledgements}
We gratefully acknowledge the support of
the National Natural Science Foundation of China (grants 12471026 -- Liu and 12571026 -- Zhang),
and the Australian Research Council (grant DP240101572 -- Molev).

\subsection*{Availability of data and materials}
No data was used for the research described in the article.

\newpage

\bigskip
\bigskip

\small

\noindent
School of Artificial Intelligence\newline
Jianghan University,
Wuhan 430056, Hubei, China\newline
{\tt ming.l1984@gmail.com}

\vspace{5 mm}

\noindent
School of Mathematics and Statistics\newline
University of Sydney,
NSW 2006, Australia\newline
{\tt alexander.molev@sydney.edu.au}

\vspace{5 mm}

\noindent
School of Mathematics and Statistics\newline
Central China Normal University, Wuhan 430079, Hubei, China\newline
{\tt jzhang@ccnu.edu.cn}

\end{document}